\documentclass[11pt,a4paper,oneside,reqno]{amsart}
\usepackage[T1]{fontenc}
\usepackage{lmodern}
\usepackage[a4paper,margin=30mm,top=28mm,bottom=29mm,headheight=14pt,headsep=13pt]{geometry}
\usepackage{mathtools,amssymb,enumitem}
\usepackage[expansion=false]{microtype}
\usepackage{xcolor}
\definecolor{link}{RGB}{13,72,95}
\usepackage[unicode,colorlinks=true,citecolor=link,linkcolor=link,urlcolor=link,
pdftitle={Finite-time convexification of embedded plane curves moving by signed powers of curvature}]{hyperref}
\usepackage{bookmark}
\setlist[enumerate]{topsep=4pt,itemsep=3pt,parsep=1pt,leftmargin=2.2em,label=\textup{(\roman*)}}
\allowdisplaybreaks[1]
\numberwithin{equation}{section}
\newtheorem{theorem}{Theorem}[section]
\newtheorem{lemma}[theorem]{Lemma}
\newtheorem{proposition}[theorem]{Proposition}
\newtheorem{corollary}[theorem]{Corollary}
\theoremstyle{definition}

\theoremstyle{remark}
\newtheorem{remark}[theorem]{Remark}
\newcommand{\R}{\mathbb R}

\newcommand{\dd}{\,\mathrm d}
\newcommand{\ep}{\varepsilon}
\newcommand{\Ga}{\Gamma}
\newcommand{\F}{F_\alpha}
\newcommand{\te}{\mathbf t}
\newcommand{\nein}{\mathbf n}
\newcommand{\rin}{r_{\rm in}}
\newcommand{\oscE}{\mathcal E}
\newcommand{\calS}{\mathcal S}

\newcommand{\norm}[1]{\left\lVert #1\right\rVert}
\newcommand{\step}[1]{\par\smallskip\noindent\emph{#1.}\enspace}
\DeclareMathOperator{\sgn}{sgn}
\DeclareMathOperator{\arctanh}{arctanh}
\DeclareMathOperator{\dist}{dist}
\DeclareMathOperator{\diam}{diam}
\begin{document}
\title[Convexification by signed powers of curvature]{Finite-time convexification of embedded plane curves moving by signed powers of curvature}
\author{Rongli Huang}
\address{School of Mathematics and Statistics, Guangxi Normal University, Guilin, Guangxi 541004, People's Republic of China}
\email{ronglihuangmath@gxnu.edu.cn}
\author{Xiaoliu Wang}
\address{School of Mathematics, Southeast University, Nanjing 210096, Jiangsu, China}
\email{xlwang@seu.edu.cn}
\thanks{R.L Huang was supported by NSFC Grant No.~12661037 and Guangxi Natural Science Foundation Grant Nos.~2026GXNSFDA00640012 and 2026GXNSFFA00640002. X.L. Wang was partially supported by the NSF of China (Grant Nos.~12471193, 12271092, 11871148, 11101078), the 2023 Qinglan Project of Jiangsu Province, and the Jiangsu Provincial Scientific Research Center of Applied Mathematics under Grant No.~BK20233002.}
\subjclass[2020]{Primary 53E10, 35K65. Secondary 35B40, 35K67}
\keywords{Curve shortening flow, signed powers of curvature, convexification, distance comparison, degenerate parabolic equations}
\begin{abstract}
We study embedded closed plane curves moving with inward normal
speed $|\kappa|^{\alpha-1}\kappa$. We prove that these curves become
strictly convex before extinction for $0<\alpha<1$ and for
$\alpha>1$. The case $\alpha=1$ is Grayson's theorem.
For sublinear powers we compare the outward speeds of two graphs
with their separation. For superlinear powers we construct a flow
with continuous curvature and derive a two-point estimate that
controls its absolute curvature. We derive a balance law for
total negative curvature in terms of the spatial derivative of the
normal speed at inflections.
For every superlinear exponent we construct smooth nonconvex
embedded initial curves for which all negative curvature disappears
on a common interval of regular existence. This construction uses
a curvature oscillation inequality and is independent of the
two-point estimate. For small initial curvature oscillation we
give an upper bound for the onset time of strict convexity.
We also obtain a Fourier expansion on the strictly convex
part of the flow when $\alpha>1/3$.
\end{abstract}
\maketitle

\section{Introduction}\label{sec:intro}

Let $\Ga_0$ be a $C^2$ embedded closed curve in the plane. Orient it
counterclockwise and write $\te$ and $\nein$ for the unit tangent and
the inward unit normal, respectively. We define the signed curvature
by $\partial_s\te=\kappa\nein$, where $s$ is arc length. We consider
the evolution
\begin{equation}\label{flow}
 \langle X_t,\nein\rangle=\F(\kappa),\qquad
 \F(z)=|z|^{\alpha-1}z\quad(z\ne0),\qquad \F(0)=0,
 \qquad \Ga_{t=0}=\Ga_0,
\end{equation}
where $\alpha>0$. A change of orientation changes both $\kappa$ and
$\nein$ by a sign. Consequently the velocity vector is geometrically
defined, including on a nonconvex arc.

For $\alpha=1$, Gage and Hamilton \cite{GH} proved that a convex
closed curve shrinks to a round point. Grayson \cite{Gr} proved that
an arbitrary embedded closed curve becomes convex before it disappears.
The distance comparison method of Huisken \cite{Hu} and the refined
chord estimate of Andrews and Bryan \cite{AB} give direct geometric
control of embedded solutions. For powers other than one, two
difficulties arise at an inflection point. The derivative of the
speed is unbounded for $0<\alpha<1$ and vanishes for $\alpha>1$.
Also, control of a sum of two signed curvatures need not yield the
corresponding control of the sum of their speeds.

At $\alpha=1/3$, Angenent, Sapiro and Tannenbaum
\cite[Theorem~15.1]{AST} proved contraction to a point together with
convergence of the total absolute curvature to $2\pi$. Chou and Zhu
\cite[Theorem~8.1]{CZ} proved for all $0<\alpha<1$ that the limiting
set is a point or a line segment and that
\begin{equation}\label{almost}
 B(t):=\int_{\Ga_t}\kappa_-\,\mathrm ds
 =\frac12\left(\int_{\Ga_t}|\kappa|\dd s-2\pi\right)
 \longrightarrow 0
 \quad\text{as }t\uparrow T ,
 \qquad \kappa_-=\max\{-\kappa,0\}.
\end{equation}
Here $T$ is the maximal time. Even if the limit is a point,
\eqref{almost} allows a concave arc to persist for every $t<T$.
The question posed in the notes to Chapter~8 of \cite[p.~245]{CZ}
is whether the negative curvature must disappear at some earlier time.

For convex curves the asymptotics of \eqref{flow} are well
understood. Huang and Bao \cite{HB} studied the general curve
shortening flow $\partial_t\gamma=G(k)k\,\nein$ under structural
assumptions on $G$, and proved that a convex curve shrinks to a point
in finite time, becomes round in the sense that the ratio of the
inradius to the circumradius tends to one, and that the curvature
blows up at the precise rate
$\int_{k(\theta,t)}^{\infty}G(x)^{-1}x^{-3}\dd x\sim T-t$;
in the homogeneous case $G(k)=|k|^{\alpha-1}$, $\alpha\ge1$, this
gives $k\sim[(1+\alpha)(T-t)]^{-1/(1+\alpha)}$, recovering the
Gage--Hamilton rate when $\alpha=1$. Huang \cite{HR} obtained the
corresponding blow-up rates for all spatial derivatives of the
curvature, extending the classical derivative estimates of Gage and
Hamilton. These convex results determine the limiting shape and the
exact blow-up rate once strict convexity is attained; in particular,
the normalised limits and the rate
$R(t)^{1+\alpha}/((1+\alpha)(T-t))\to1$ asserted in
Theorems~\ref{thm:main} and~\ref{thm:super} follow from this convex
theory, whereas the novelty of the present paper is the finite-time
strict convexification of non-convex embedded curves.

The integral decay in \eqref{almost} is the starting point for
our treatment of sublinear powers. Suppose a concave arc
survives. Its tangent directions eventually lie in an arbitrarily
small angular interval. In suitable coordinates we can write the
curve as two graphs and compare their separation with the outward
speed on either one. At a first contact the outward speed on the
opposite graph is no larger. This observation gives a one-sided
linearisation of the graph equation even when the opposite graph
changes the sign of its curvature. The resulting bound on the
negative curvature is small compared with the transverse width
of the curve. It is this comparison of scales that allows us to
use the area and chord estimates below.

For superlinear powers a potential obstruction is the degeneracy
$\F'(0)=0$. On a smooth concave arc the reaction terms in the
evolution of $\kappa_-\dd s$ cancel. The remaining term is a
boundary flux. A continuous curvature need not have a finite
spatial derivative at an inflection, even when the velocity has
a nonzero derivative there. In Section~\ref{sec:pre} we formulate
the balance in terms of the velocity and isolate a sufficient
condition for conservation on a time interval. In
Section~\ref{sec:local} we exhibit closed curves for which
$B$ decreases from a positive value to zero.

\subsection{Main results}
Write $L(t)$ for the length and $\rin(t)$ for the inradius of the
bounded component of $\R^2\setminus\Ga_t$. We say that the flow
\emph{becomes strictly convex} if there is $t_0<T$ such that
$\kappa(\cdot,t)>0$ for all $t_0<t<T$. We use geometric solutions
with continuous curvature at positive times, as specified in
Section~\ref{sec:pre}. In particular, higher derivatives of curvature
at an inflection point are not assumed to exist.

\begin{theorem}\label{thm:main}
Let $0<\alpha\leq1$. For every $C^2$ embedded closed plane
curve $\Ga_0$, the solution of \eqref{flow} remains embedded, becomes
strictly convex, and shrinks to a point $P$ in finite time $T$.
For $\alpha=1/3$ the area-normalised curves centred at $P$ converge
smoothly to an ellipse. For $1/3<\alpha\leq1$, with $R(t)=L(t)/(2\pi)$,
\[
  \frac{\Ga_t-P}{R(t)}\longrightarrow\mathbb S^1
    \quad\text{smoothly},\qquad
  \lim_{t\uparrow T}\frac{R(t)^{1+\alpha}}{(1+\alpha)(T-t)}=1 .
\]
Convergence of curves is understood up to reparametrisation.
\end{theorem}

The endpoint $\alpha=1$ is Grayson's theorem \cite{Gr}, with the
classical smoothing of $C^2$ data. We state the degenerate case
separately, since it requires a construction of the solution and a
different proof of positivity. For all $\alpha>0$ set
\begin{equation}\label{time}
 p=1+\alpha,\qquad
 R=\frac{L}{2\pi},\qquad
 \tau(t)=\int_0^t R(u)^{-p}\dd u .
\end{equation}
Let $d$ denote the Euclidean distance between two points of $\Ga_t$
and let $\ell$ denote the length of the shorter arc joining them.

\begin{theorem}\label{thm:fast}
For $\alpha\geq1$ consider the maximal embedded solution of
Proposition~\ref{prop:local}. There is $a_0>0$, depending only
on $\Ga_0$, such that, for $a=a_0e^{-\tau}$ and every $0\leq t<T$,
the following assertions hold.
\begin{enumerate}
\item For each pair of distinct points,
\begin{equation}\label{chordfast}
 d\geq\frac{2R}{a}\arctan\!\left(a\sin\frac{\ell}{2R}\right).
\end{equation}
In particular $d\geq c\ell$, where $c=2\arctan(a_0)/(\pi a_0)$.
\item On the entire time slice,
\begin{equation}\label{curvfast}
 R^2\norm{\kappa}_\infty^2\leq1+2a^2 .
\end{equation}
\end{enumerate}
\end{theorem}

For $\alpha=1$ these estimates are due to Andrews and Bryan
\cite{AB}. The passage to \eqref{curvfast} uses the cubic term
of the profile in \eqref{chordfast}. A lower bound of the form
$d\geq c\ell$ with $c<1$ alone would give no such information.

\begin{theorem}\label{thm:criteria}
Let $\alpha>0$ and put
\begin{equation}\label{threshold}
 \oscE(t)=L(t)\int_{\Ga_t}\kappa^2\dd s-4\pi^2,\qquad
 H_\alpha=8\pi\big(2^{2/(p+2)}-1\big)\sqrt{\frac{\alpha}{p^3}} .
\end{equation}
Assume $\oscE(0)<H_\alpha$. If $0<h<T$ and the curvature
has a zero on each time slice of $[0,h]$, then
\begin{equation}\label{tstar}
 h\leq t_{\rm b}:=\frac{R(0)^p}{p}
 \left[1-\left(1-\frac{\oscE(0)^2}{H_\alpha^2}\right)^{1/4}\right].
\end{equation}
In particular, if a strictly convex slice occurs, then
$t_{\rm c}=\inf\{t\in[0,T):\min_{\Ga_t}\kappa>0\}\leq t_{\rm b}$.
\end{theorem}

The interval formulation allows one to prove loss of negative
curvature in explicit examples by local existence alone. Our
general result for superlinear powers uses Theorem~\ref{thm:fast}.

\begin{theorem}\label{thm:super}
Let $\alpha>1$ and let $\Ga_0$ be a $C^2$ embedded closed plane
curve. The solution constructed in Proposition~\ref{prop:local}
is unique as a geometric solution in the class of
Section~\ref{sec:pre}. It remains embedded until a finite time $T$,
becomes strictly convex before $T$, and contracts to a point $P$.
The curves $(\Ga_t-P)/R(t)$ converge smoothly to the unit circle
up to reparametrisation, and $R(t)^p/(p(T-t))\to1$.
\end{theorem}

In Theorem~\ref{thm:super} it is the curvature itself that is
continuous across an inflection. Spatial differentiability of
curvature at its zeros is not part of the solution class.
The normalised limits in Theorems~\ref{thm:main}
and~\ref{thm:super} follow from the
convex theory \cite{A96,A98,A03,ST,HB,HR} once strict convexity is known.
For $0<\alpha<1/3$ even convex solutions can have unbounded
isoperimetric ratio \cite{A02}. The exponent $1/2$ will separate
two proofs of convexification, whereas $1/3$ enters in the description
of the limiting shape.

\subsection{Outline of the proofs}
Section~\ref{sec:pre} establishes the two-point variation formulas,
the fixed-time chord expansion and the negative-curvature balance.
In Section~\ref{sec:diss} we show that persistence of negative
curvature forces $\rin/L\to0$. Section~\ref{sec:cap} gives a
pointwise comparison between outward speed and transverse width.
It also bounds the area of the enclosed domain from below by
a fixed multiple of the area of a circumscribing rectangle.

In Section~\ref{sec:critical} we combine these estimates with the
area variation when $\alpha<1/2$. When $1/2\leq\alpha<1$ we
estimate the integral of $|\kappa|^{1+\alpha}$ on a short arc
whose chord is small relative to its length. The constant matters
at the endpoint. Section~\ref{sec:criteria} proves the quantitative
time estimate in Theorem~\ref{thm:criteria}.

For the degenerate equation we construct the flow by regularisation
in Section~\ref{sec:local} and apply the preceding time estimate
to a family of closed curves. We then use the determinant of the
two-point Hessian to prove Theorem~\ref{thm:fast} and establish strict
convexity for Theorem~\ref{thm:super} in Section~\ref{sec:fast}.
Finally, Section~\ref{sec:asym}
gives an expansion of the curvature after convexification in the
length normalisation \eqref{time}. Appendix~\ref{app:support} gives
a second argument for $1/3<\alpha<1$ using the support function
of the convex hull and the area of the original domain.

\section{Geometric preliminaries and the two-point variation}\label{sec:pre}

All times in this paper refer to the inward speed in \eqref{flow}.
We use $\mathbb T$ for a parameter circle. When an angle is the
parameter we identify $\mathbb T$ with $\R/(2\pi\mathbb Z)$.

\subsection{Solutions and variations of length}
We work up to time-dependent changes of parameter. Locally at
positive times the curve is a graph with two continuous spatial
derivatives and one continuous time derivative. We require its
normal velocity to satisfy \eqref{flow}. We also use a
material parametrisation with $X_t=\F(\kappa)\nein$, positive metric
factor $G=|X_\xi|$ and $\te_\xi=G\kappa\nein$ continuous. We will
only use the material description when it is supplied by the
construction. Spatial $C^2$ regularity throughout refers to arc length
or regular graph coordinates. We take the initial curve in the
$C^1$ sense, with the short-time curvature bound of the regularised
construction. For $0<\alpha<1$ we use the solution of
\cite[Chapter~8]{CZ}, and for $\alpha\geq1$ we give the construction
in Section~\ref{sec:local}. On compact time intervals of bounded
curvature the metric of the smooth normal approximations is
uniformly equivalent to its initial value, since
$\partial_t\log G=-\kappa F_\delta(\kappa)$. In particular their
constant-speed reparametrisations have uniformly Lipschitz
tangents. At the initial time, uniform convergence of the positions
and this tangent bound give $C^1$ convergence in constant-speed
coordinates, with basepoints chosen consistently. Indeed, along
any subsequence one may take a further $C^1$ limit. It parametrises
the initial embedding once, since the winding number about a fixed
interior point is preserved under sufficiently small uniform
perturbations. The orientation, constant speed and basepoint then
determine this parametrisation uniquely.

If the tangential velocity is $\zeta=\langle X_t,\te\rangle$,
an oriented arc from $P$ to $Q$ has length derivative
\begin{equation}\label{length}
 \ell_t=\zeta_Q-\zeta_P-\int_P^Q|\kappa|^p\dd s,\qquad
 L_t=-\int_{\Ga_t}|\kappa|^p\dd s.
\end{equation}
These identities do not require spatial differentiability of the
velocity. In a local regular graph parametrisation, join $X(\cdot,t)$
to $X(\cdot,t+h)$ by their linear interpolation $Y_\lambda$,
$0\leq\lambda\leq1$. Write $Z_h=(X(\cdot,t+h)-X(\cdot,t))/h$.
Differentiating the length of $Y_\lambda$ in $\lambda$ and integrating
by parts gives the difference quotient of the arc length as
\[
 \int_0^1\left(
 [\langle\te_\lambda,Z_h\rangle]_P^Q
 -\int_{Y_\lambda}\langle\kappa_\lambda\nein_\lambda,Z_h\rangle
       \dd s_\lambda\right)\dd\lambda .
\]
The interpolating curves converge in $C^2$ and $Z_h$ converges
uniformly. Passing to the limit proves \eqref{length}, first on one
chart and then by addition. At a moving cut the two boundary terms
cancel. The same argument works in a normal graph over a smooth
closed reference curve near a fixed time.

The turning number is one. H\"older's inequality and \eqref{length}
give
\begin{equation}\label{radius}
 -L_t/L\geq R^{-p},\qquad
 (R^p)_t\leq-p,\qquad
 T\leq R(0)^p/p .
\end{equation}
Under a dilation of space by $b>0$ the corresponding time is dilated
by $b^p$.

\subsection{The Hessian at a contact pair}
Take two distinct points $P,Q$ and a smooth function
$\psi=\psi(\ell,L,t)$, symmetric under $\ell\mapsto L-\ell$.
When working near a given pair we label the points in the positive
direction along a chosen shorter arc. At $\ell=L/2$ we continue
this same oriented arc locally, using the symmetry of $\psi$.
Suppose $d-\psi$ has a spatial minimum of zero there. Put
\[
 \omega=\frac{X(Q)-X(P)}{d},\qquad
 \rho=(1-\psi_\ell^2)^{1/2},\qquad 0\leq\psi_\ell<1 .
\]
First variation in the two arc length variables gives
\begin{equation}\label{firstvar}
 \langle\omega,\te_P\rangle=\langle\omega,\te_Q\rangle=\psi_\ell.
\end{equation}
By \eqref{length} the contribution of the tangential velocities
to $\partial_t(d-\psi)$ vanishes. We henceforth write $d_t$ and
$\ell_t$ at contact for their pure normal variations.

\begin{lemma}\label{lem:hess}
If $\te_P=\te_Q$, then $d_t\geq0$. Otherwise put
\[
 b_1=\kappa_P\langle\omega,\nein_P\rangle/\rho,\qquad
 b_2=-\kappa_Q\langle\omega,\nein_Q\rangle/\rho .
\]
Then
\begin{equation}\label{velocity}
 d_t=-\rho\big(\F(b_1)+\F(b_2)\big)
\end{equation}
and
\begin{equation}\label{hess}
 \begin{pmatrix}
 \rho^2/d-\rho b_1-\psi_{\ell\ell} & \rho^2/d+\psi_{\ell\ell}\\
 \rho^2/d+\psi_{\ell\ell} & \rho^2/d-\rho b_2-\psi_{\ell\ell}
 \end{pmatrix}\succeq0 .
\end{equation}
In particular, if $0<\alpha<1$ and $\psi_{\ell\ell}\leq0$, then in
both cases
\begin{equation}\label{slowvar}
 d_t\geq-2^{1+\alpha}\rho^{1-\alpha}(-\psi_{\ell\ell})^\alpha .
\end{equation}
\end{lemma}

\begin{proof}
Let $u,v$ be signed arc length coordinates at $P,Q$. With
$\Delta=X(Q)-X(P)$ one has
\[
 d_{ij}=\frac{\langle\Delta_i,\Delta_j\rangle
 -\langle\Delta_i,\omega\rangle\langle\Delta_j,\omega\rangle}{d}
 +\langle\Delta_{ij},\omega\rangle,\qquad i,j\in\{u,v\}.
\]
If the tangents agree, the second variation along $(1,1)$ yields
$(\kappa_Q-\kappa_P)\langle\nein_P,\omega\rangle\geq0$.
Monotonicity of $\F$ gives the same inequality with $\kappa$
replaced by $\F(\kappa)$, as desired.

Otherwise the components of the tangents perpendicular to $\omega$
are opposite and have magnitude $\rho$. The perpendicular components
of $\Delta_u=-\te_P$ and $\Delta_v=\te_Q$ are therefore equal.
Using $\ell_u=-1$, $\ell_v=1$ proves \eqref{hess}. Oddness of the
speed gives \eqref{velocity}. Applying \eqref{hess} to $(1,-1)$
yields $\rho(b_1+b_2)\leq-4\psi_{\ell\ell}$. If $b_1+b_2\leq0$,
the velocity in \eqref{velocity} is nonnegative. If the sum is
positive, for $0<\alpha<1$ we have
\[
 \F(b_1)+\F(b_2)\leq2^{1-\alpha}(b_1+b_2)^\alpha .
\]
For two nonnegative arguments this is concavity. For opposite signs
it follows from $(x+y)^\alpha\leq x^\alpha+y^\alpha$ for $x,y\geq0$.
Substitution proves \eqref{slowvar}.
\end{proof}

\begin{lemma}\label{lem:in}
If $d\geq c\ell$ for every pair of points on every curve in a family
of embedded closed curves, with the same $c>0$, then the inradius
satisfies $\rin\geq c' L$ for some $c'>0$ depending only on $c$.
\end{lemma}
\begin{proof}
Otherwise normalise a sequence to length one, translate the starting
points to zero and use unit speed on $\R/\mathbb Z$. A uniformly
convergent subsequence has a limit satisfying the same lower distance
bound and the unit Lipschitz upper bound. Its image is a Jordan curve.
Choose a closed disc strictly inside its bounded component. Uniform
convergence gives a straight-line homotopy avoiding this disc for all
large indices, so the winding number about its centre is nonzero.
The whole disc is then enclosed, a contradiction.
\end{proof}

\subsection{Small chords at a fixed time}

\begin{lemma}\label{lem:cubic}
Fix a point $P$ of a $C^2$ immersed curve at one time and
parametrise by arc length from $P$. With $d=|X(\ell)-X(0)|$ and
$\omega_P(\ell)=\sup_{0\leq s\leq\ell}|\te_s(s)-\te_s(0)|$ one has
\begin{equation}\label{cubic}
 \left|d^2-\ell^2+\frac{\kappa(P)^2\ell^4}{12}\right|
 \leq \frac{\ell^4}{12}\big(2|\kappa(P)|+\omega_P(\ell)\big)
                         \omega_P(\ell).
\end{equation}
Consequently $d=\ell-\kappa(P)^2\ell^3/24+o(\ell^3)$.
\end{lemma}
\begin{proof}
The identity $X(\ell)-X(0)=\int_0^\ell\te(s)\dd s$ and
$|\te|=1$ give
\[
 d^2=\ell^2-\frac12\int_0^\ell\int_0^\ell
                 |\te(s)-\te(u)|^2\dd s\dd u .
\]
Write $\te(s)-\te(u)=(s-u)\te_s(0)+E(s,u)$. By the fundamental
theorem of calculus $|E(s,u)|\leq |s-u|\omega_P(\ell)$.
Expand the square and use
$\frac12\int_0^\ell\int_0^\ell(s-u)^2\dd s\dd u=\ell^4/12$.
This proves \eqref{cubic}. Since $\te_s=\kappa\nein$ is continuous,
$\omega_P(\ell)\to0$. Divide $d^2-\ell^2$ by $d+\ell\sim2\ell$.
In particular this proof works when $\kappa(P)=0$.
\end{proof}

\subsection{The flux of total negative curvature}\label{sec:balance}

We use $B=\int\kappa_-\dd s$ for every $\alpha>0$. The condition
$B=0$ is equivalent to $\kappa\geq0$ on the slice. A zero of
curvature may remain, so strict positivity requires a further
argument. On an arc where $\kappa<0$, in the normal gauge, the
two reaction terms in $\partial_t(-\kappa\dd s)$ cancel and
\[
 \partial_t(-\kappa\dd s)=-V_{ss}\dd s,\qquad V=\F(\kappa).
\]
Integrating this identity up to an inflection requires care.
We give an integrated formula which makes no hypothesis on the
number, order or measure of curvature zeros.

\begin{proposition}\label{prop:balance}
Let $[a,b]\subset(0,T)$ be a compact interval of regular existence.
Take a smooth nondecreasing function $\chi$ with values in $[-1,0]$,
equal to $-1$ on $(-\infty,-1]$ and to zero on $[-1/2,\infty)$.
Put $\chi_\ep(z)=\chi(z/\ep)$. Then
\begin{equation}\label{balance}
 B(a)-B(b)=\lim_{\ep\downarrow0}
       \int_a^b\int_{\Ga_t}\chi_\ep'(V)|V_s|^2\dd s\dd t\geq0 .
\end{equation}
The integrand is defined to be zero off the transition region.
If $V_s$ is continuous near the zero set on the interval and each
zero of $V$ is simple, then
\begin{equation}\label{fluxtrace}
 B'(t)=-\sum_{V(P,t)=0}|V_s(P,t)|,\qquad a<t<b .
\end{equation}
\end{proposition}

\begin{proof}
Put $H_\ep(z)=\int_0^z\chi_\ep(\F(y))\dd y$. It vanishes in a
neighbourhood of $[0,\infty)$ and differs from $z_-$ by at most
$\ep^{1/\alpha}$. The integrand $H_\ep(\kappa)$ and its
derivatives are supported away from the zero set for fixed $\ep$.
On this support the graph equation is smooth and locally uniformly
parabolic, and the usual evolution identities apply. More explicitly,
in a chart moving with tangential speed $\zeta$, the extra term
in the evolution of $H_\ep(\kappa)\dd s$ is
$\partial_s(\zeta H_\ep(\kappa))\dd s$. Its integral vanishes on the
closed curve. One may equally compute in normal coordinates on the
support, since all terms are identically zero near every inflection.
After integration by parts this gives
\begin{align*}
 \frac{\mathrm d}{\mathrm dt}\int_{\Ga_t}H_\ep(\kappa)\dd s
 &=-\int_{\Ga_t}\chi_\ep'(V)|V_s|^2\dd s\\
 &\quad+\int_{\Ga_t}\kappa V
       \big(\kappa\chi_\ep(V)-H_\ep(\kappa)\big)\dd s .
\end{align*}
In fact $|z\chi_\ep(\F(z))-H_\ep(z)|\leq\ep^{1/\alpha}$:
the derivative of $H_\ep$ is constant for $z\leq-\ep^{1/\alpha}$
and for $z\geq0$, and its variation on the intervening interval
is one. Hence the time integral of the last term is bounded by
$\ep^{1/\alpha}\int_a^b\int|\kappa|^p\dd s\dd t
=\ep^{1/\alpha}(L(a)-L(b))$. Integration and uniform convergence
of $H_\ep$ prove \eqref{balance}.

Under the additional hypotheses, the zeros lie locally on finitely
many disjoint branches on each short time interval. Indeed, near a
zero $V_s$ has one strict sign and the values at two nearby spatial
endpoints have opposite signs. Compactness gives finitely many
such time intervals, with $|V|$ bounded below away from the
corresponding neighbourhoods. On each branch, changing variable
from arc length to $y=V$ on its negative side gives the contribution
\[
 \int_{-\ep}^{-\ep/2}\chi_\ep'(y)
         |V_s(P(y,t),t)|\dd y
 \longrightarrow |V_s(P(0,t),t)|.
\]
Convergence is locally uniform in time because $\int\chi_\ep'=1$.
The limiting sum is continuous. Apply \eqref{balance} on arbitrary
subintervals to obtain \eqref{fluxtrace}.
\end{proof}

\begin{corollary}\label{cor:conditional}
Suppose $\alpha>1$ and that $\kappa_s$ is continuous near the
curvature zeros throughout a compact regular time interval, with
all these zeros simple as zeros of $\kappa$. Then $B$ is constant
on that interval.
\end{corollary}
\begin{proof}
Here simplicity is imposed on $\kappa$, so \eqref{fluxtrace} need
not apply to $V$. By compactness and local monotonicity of $\kappa$,
the length of $\{-\ep<V<-\ep/2\}$ is $O(\ep^{1/\alpha})$ uniformly
in time. There $|V_s|=\alpha|\kappa|^{\alpha-1}|\kappa_s|
\leq C\ep^{(\alpha-1)/\alpha}$. The inner integral in
\eqref{balance} is at most $C\ep^{1-1/\alpha}$, which tends to zero.
\end{proof}

For $\alpha=1$, \eqref{fluxtrace} reduces at simple zeros to
$B'=-\sum|\kappa_s|$. For $\alpha\ne1$, the value or limiting
behaviour of $\F'$ at zero alone does not determine the flux.
Even if $V_s$ has an absolutely continuous representative on a
closed concave arc, the boundary term on an arc $(s_1,s_2)$ is
$V_s(s_1+)-V_s(s_2-)$. Its evaluation requires the interior
traces of the product $\F'(\kappa)\kappa_s$. For example, for
the smooth approximations $F_\delta$ in \eqref{regspeed}, the
profiles $k_\delta(s)=F_\delta^{-1}(s)$ satisfy
$F_\delta'(0)k_\delta'(0)=1$ for every $\delta$. This elementary
example concerns the chain rule. The next example realises
nonzero flux in a geometric evolution.

\begin{remark}[A rotating arc]\label{rem:rotating}
Let $J$ denote rotation by $\pi/2$. For the rotating-curve
kinematics see \cite[Section~2]{FGT}. Consider the local system
\[
 \gamma'=\te,\qquad \te'=\F^{-1}(\gamma\cdot\te)J\te,\qquad
 \gamma(0)=0,\quad \te(0)=(1,0).
\]
Continuity of the vector field gives a local solution on both
sides of zero, with $|\te|\equiv1$. Thus $\gamma$ is $C^2$ and
$\F(\kappa)=\gamma\cdot\te$. The rotating arc
$X(s,t)=e^{tJ}\gamma(s)$ satisfies \eqref{flow} locally, since
$\langle J\gamma,J\te\rangle=\gamma\cdot\te$. Its velocity satisfies
\[
 V(0)=0,\qquad V_s=1+\kappa\gamma\cdot J\te,\qquad V_s(0)=1 .
\]
Hence $\kappa(s)=\sgn(s)|s|^{1/\alpha}(1+o(1))$. For $\alpha>1$
the slope of curvature is unbounded at the inflection. For
$0<\alpha<1$ its derivative at zero vanishes. In both cases
the speed has the same nonzero derivative there.
This is a local example. A closed embedded example is given in
Corollary~\ref{cor:dents}.
\end{remark}

\section{Dissipation of negative curvature for sublinear powers}\label{sec:diss}

Throughout Sections~\ref{sec:diss}--\ref{sec:critical} we assume
$0<\alpha<1$. By \cite[Proposition~8.3 and Theorem~8.1]{CZ}, the
embedded solution exists uniquely up to a finite maximal time $T$,
its absolute curvature is unbounded as $t\uparrow T$, and
\eqref{almost} holds. If $\kappa\geq0$ on a time slice, cut the curve
at a point of positive curvature and apply \cite[Lemma~8.6(a)]{CZ}
to the resulting arc. The curvature becomes positive immediately. Thus, for
$0<\alpha<1$, the first weakly convex time and the infimum of
strictly convex times coincide whenever the former exists.
A positive minimum cannot decrease, by the curvature equation where
$\kappa>0$. Thus, when arguing by contradiction, we may assume
$B(t)>0$ for all $0<t<T$.

\subsection{An extinction inequality}
Set
\[
 u=\kappa_-,\quad v=u^\alpha,\quad E=\int_{\Ga_t}u^p\dd s,\quad
 D=\int_{\Ga_t}|v_s|^2\dd s,\quad
 \beta=\frac{1-\alpha}{p},\qquad b=\frac{1+3\alpha}{p}.
\]
Differential inequalities for energies obtained by approximation
will mean inequalities integrated over arbitrary compact time
intervals. In particular, a negative singular part of the
distributional derivative is allowed.

\begin{lemma}\label{lem:diss}
For all sufficiently late times one has
\begin{equation}\label{ed}
 E'\leq-\frac p2 D .
\end{equation}
As long as $E>0$ on this time interval, one has
\begin{equation}\label{eext}
 (E^\beta)'\leq-\frac{1-\alpha}{2}\,m_-^{-b}
 \leq-\frac{1-\alpha}{2}\,L^{-b},\qquad
 m_-(t)=\mathcal H^1\{X\in\Ga_t:\kappa(X,t)<0\}.
\end{equation}
\end{lemma}
\begin{proof}
For a smooth increasing odd speed $F$ in the purely normal
parametrisation, the evolution identities are
\begin{equation}\label{evol}
 \kappa_t=(F(\kappa))_{ss}+\kappa^2F(\kappa),\qquad
 \partial_t\dd s=-\kappa F(\kappa)\dd s .
\end{equation}
For $F=\F$ they imply
\begin{equation}\label{eneg}
 E'\leq-pD+\alpha\int_{\Ga_t}u^{2p}\dd s .
\end{equation}
We justify this passage across the zero set. Use the regularisation
in \cite[(8.2)]{CZ}, with the parameter written as $\delta^2$,
\begin{equation}\label{regspeed}
 F_\delta(z)=\alpha\int_0^z(\delta^2+y^2)^{(\alpha-1)/2}\dd y,
 \qquad W_\delta(z)=\int_0^z F_\delta(y)\dd y .
\end{equation}
For the approximating curve put $u_\delta=(\kappa_\delta)_-$.
Since the derivative of $W_\delta(z_-)$ is $-F_\delta(z_-)$,
integration by parts gives
\begin{align*}
 \frac{\mathrm d}{\mathrm dt}\int W_\delta(u_\delta)\dd s
  &=-\int|\partial_s F_\delta(u_\delta)|^2\dd s\\
  &\quad+\int\left(u_\delta^2 F_\delta(u_\delta)^2
       -u_\delta F_\delta(u_\delta)W_\delta(u_\delta)\right)\dd s .
\end{align*}
The chain rule here applies to the Lipschitz truncation at zero.
On positive compact time intervals the approximation in
\cite[Section~8.1]{CZ} gives convergence of the curves and curvatures
in regular coordinates. The gradient term is lower semicontinuous
after integration in time. As $W_\delta(u)\to u^p/p$, multiplication
by $p$ gives \eqref{eneg}. One may restart the approximation on
successive short intervals using uniqueness.

The total signed curvature is $2\pi$, so $v$ has a zero.
For almost every time integrate $v^{1+1/(2\alpha)}$ from a zero
to a maximum point. Cauchy--Schwarz gives
\[
 \norm{v}_\infty^{1+1/(2\alpha)}
 \leq \left(1+\frac1{2\alpha}\right)
 \int u^{1/2}|v_s|\dd s
 \leq\left(1+\frac1{2\alpha}\right)\sqrt{BD}.
\]
Consequently
\[
 \int u^{2p}\dd s\leq B\norm{u}_\infty^{1+2\alpha}
 \leq\left(1+\frac1{2\alpha}\right)^2 B^2 D .
\]
Equation \eqref{almost} now implies \eqref{ed}.

Integrate $v_s$ from the endpoint of the negative component containing
a maximum of $v$. This gives $\norm{v}_\infty^2\leq m_- D$. Also
$E\leq m_-\norm{v}_\infty^{p/\alpha}$, whence
$D\geq m_-^{-b}E^{1-\beta}$. On any compact interval where $E>0$,
$E$ is continuous and nonincreasing by \eqref{ed}. The chain rule for
continuous functions of bounded variation applied to $E^\beta$
proves \eqref{eext}.
\end{proof}

\begin{proposition}\label{prop:thin}
If the solution never becomes strictly convex, then for all
sufficiently late times
\begin{equation}\label{necessary}
 T-t\leq \frac{2}{1-\alpha} E(t)^\beta L(t)^b,\qquad
 \frac{\rin(t)}{L(t)}\longrightarrow0 .
\end{equation}
The enclosed area satisfies $A(t)\leq C L(t)^{1-\alpha}(T-t)$.
\end{proposition}
\begin{proof}
Integrate \eqref{eext} from $t$ to $t'<T$, use $L(u)\leq L(t)$
for $u\geq t$, and let $t'\uparrow T$. This gives the first estimate.
Since $E$ is bounded on the final interval and
$b-p=\alpha(1-\alpha)/p>0$, it follows that
$(T-t)/L(t)^p\to0$ if $L\to0$. The same conclusion is immediate
if $L$ has a positive limit. A disc of radius $r<\rin(t)$ in the
enclosed domain evolves as a disc of radius
$(r^p-p(u-t))^{1/p}$ until it vanishes. Containment and the fact that
the limiting set has empty interior imply $r^p\leq p(T-t)$.
Indeed, a positive disc persisting at $T$ would be contained in
the limiting convex hull, which is a point or a segment.
Letting $r\uparrow\rin(t)$ proves \eqref{necessary}.

Finally $A(T-)=0$ since the limiting convex hull has zero area.
The area variation $A'=-\int_{\Ga_t}\F(\kappa)\dd s$ gives
\[
 |A'(u)|\leq\int|\kappa|^\alpha\dd s
 \leq L(u)^{1-\alpha}(2\pi+2B(u))^\alpha .
\]
Integration using the monotonicity of $L$ gives the asserted area bound.
\end{proof}

\section{Outward speed and transverse width}\label{sec:cap}

Assume for the rest of this section that negative curvature persists
up to $T$. A concave portion moves outwards.
We compare its speed with the distance to the opposite side of
the curve along a fixed family of parallel lines. The opposite
side may itself be concave. This is why both sides must enter the
comparison at the same time.

\subsection{Two graph representations}
We recall more precisely the consequences of
\cite[Section~8.2]{CZ} used below. On a final time interval the
numbers of maximal convex and concave arcs are finite and constant,
and the arcs can be followed in time. On a concave arc the lifted
tangent angle is nonincreasing along the orientation. Its range is
an interval whose endpoints move strictly inwards in time
\cite[Lemma~8.11]{CZ}. The same nesting holds for convex arcs.
Straight portions between opposite signs can be assigned to either
adjacent closed arc, since they contribute no turn. The absolute turn
on every concave arc tends to zero by \eqref{almost}. There is thus
a finite set $\mathcal V\subset\mathbb S^1$ of limiting tangent
directions for the concave arcs.

\begin{lemma}\label{lem:graphs}
Fix orthonormal coordinates in which neither vertical direction lies
in $\mathcal V$. There is $t_0<T$ such that for all $t\geq t_0$ the
curve is the union of the graphs
\[
 y=f(x,t),\qquad y=h(x,t),\qquad l(t)\leq x\leq b(t),
 \qquad f>h\ \text{in the interior}.
\]
The slopes at all points of negative curvature are bounded by a
constant independent of $t$.
\end{lemma}

\begin{proof}
Choose small closed angular neighbourhoods of both vertical
directions disjoint from $\mathcal V$. At late times every point
with a tangent in these neighbourhoods has $\kappa\geq0$.
In fact the curvature is positive at every vertical tangency.
To see this, fix such a tangency at a late time $t$ and lift the
tangent angle locally. On the component of the preimage of the open
angular neighbourhood containing this point the angle is nondecreasing. The component passes
from the lower to the upper endpoint of the angular interval,
since the whole curve has turning number one. Choose points on the
two sides of the given level with positive curvature and with
tangent angles still in the neighbourhood. By continuity the tangent directions
on the entire compact subarc between them stay inside the chosen
angular neighbourhood on a short time interval ending at $t$.
Thus the curvature there stays nonnegative, and continuity of the
endpoint curvatures keeps both boundary values strictly positive.
Apply \cite[Lemma~8.6(a)]{CZ} at the beginning of this interval.
Once positive, the minimum on this arc stays positive by the
interior minimum principle and the positive lateral boundary values.
This also excludes a vertical straight portion.

Both vertical directions are therefore regular values of the tangent
map with only positive preimages. Its degree is one, so each has
one preimage. These are the two horizontal extrema. Embeddedness
and horizontal monotonicity between them give the asserted graphs.

Moreover, the tangent directions on all negative arcs have a
uniform positive angular separation from the two verticals, so
the absolute slopes on those arcs are uniformly bounded.
\end{proof}

\subsection{Simultaneous comparison of the two velocities}
Fix one coordinate system as in Lemma~\ref{lem:graphs}. At fixed
horizontal coordinate the upper and lower graph equations are
\begin{equation}\label{grapheq}
\begin{gathered}
 f_t=G(f_x,f_{xx}),\qquad h_t=G(h_x,h_{xx}),\\
 G(P,Q)=g_0(P)\F(Q),\qquad g_0(P)=(1+P^2)^{(1-3\alpha)/2}.
\end{gathered}
\end{equation}
Indeed, the curvature with respect to the upward normal is
$Q/(1+P^2)^{3/2}$, and the vertical speed equals the normal
speed times $(1+P^2)^{1/2}$. The oddness of $\F$ allows us to
use the upward normal on either graph. Set
\[
 w=f-h,\qquad u=(f_t)_+,\qquad v=(-h_t)_+ .
\]
Thus the positive sets of $u$ and $v$ correspond exactly to negative
curvature on the upper and lower graphs, respectively. We first
record a scalar inequality.

\begin{lemma}\label{lem:algebra}
Fix $K<\infty$. Suppose $|P|\leq K$, $Q>0$ and write
\[
 U=G(P,Q),\quad a=G_Q(P,Q)=\alpha U/Q,\quad
 b_0=G_P(P,Q)=U g_0'(P)/g_0(P).
\]
For every pair $(Y,Z)$ with $Z\geq0$, and also for every pair with
$Z<0$, $|Y|\leq K$ and $-G(Y,Z)\leq U$, one has
\begin{equation}\label{tangentbound}
 G(Y,Z)\leq U+a(Z-Q)+b_0(Y-P)+C U(Y-P)^2
\end{equation}
for a constant $C$ depending only on $\alpha,K$.
\end{lemma}
\begin{proof}
For $Z\geq0$ maximise $g_0(Y)Z^\alpha-aZ$ in $Z$. Its maximum is
\[
 (1-\alpha)U\left(\frac{g_0(Y)}{g_0(P)}\right)^{1/(1-\alpha)} .
\]
As a function of $Y$, this expression has value $(1-\alpha)U$
and derivative $b_0$ at $P$. Its second derivative is bounded in
absolute value by $CU$ on $\R$. Indeed the power of $1+Y^2$ is
$(1-3\alpha)/(2(1-\alpha))<1/2$ and $|P|\leq K$.
Taylor's formula proves \eqref{tangentbound} since $aQ=\alpha U$.

If $Z<0$, put $\xi=-G(Y,Z)/U\in[0,1]$. Then
\[
 \frac{G(Y,Z)-aZ}{U}
 =-\xi+\alpha\left(\frac{g_0(P)}{g_0(Y)}\right)^{1/\alpha}
             \xi^{1/\alpha}
 \leq\max\left\{0,\alpha\left(\frac{g_0(P)}{g_0(Y)}\right)^{1/\alpha}-1\right\}
\]
by convexity in $\xi$. For $|Y-P|$ sufficiently small the upper
bound is zero, while
$1-\alpha+(g_0'/g_0)(P)(Y-P)\geq(1-\alpha)/2$.
Both assertions hold uniformly on $[-K,K]$. Outside this
neighbourhood all terms are bounded and a uniform multiple of
$(Y-P)^2$ suffices. This proves the second case.
\end{proof}

\begin{proposition}\label{prop:width}
For the fixed graph representation there is a constant $C$ such that
\begin{equation}\label{wcomp}
 \max\{(f_t)_+,(-h_t)_+\}\leq C(f-h)
 \qquad(l(t)<x<b(t),\quad t_0\leq t<T).
\end{equation}
\end{proposition}
\begin{proof}
On $\{u>0\}$ the upper graph is smooth by local parabolic regularity,
since $f_{xx}>0$ there. Differentiation of \eqref{grapheq} gives
\begin{equation}\label{ueq}
 u_t=a u_{xx}+b_0u_x,\qquad
 a=G_Q(f_x,f_{xx}),\quad b_0=G_P(f_x,f_{xx}).
\end{equation}
The corresponding statement for $v$ follows by replacing $(f,h)$
by $(-h,-f)$. On any compact time interval starting at $t_0$ the
two positive sets stay away from the endpoint curves $x=l(t),b(t)$.
Indeed the tangents there are vertical and the slopes on the positive
sets are bounded by Lemma~\ref{lem:graphs}. By continuity the
positive sets have closures in the interior of the spatial domain
on each such compact interval.

Both $u,v$ have a common time-independent upper bound $U_0$.
For example, compare $u$ with
$\sup_x u(x,t_0)+\ep(1+t-t_0)$ on a compact interval.
A first contact must be interior with $u>0$, where \eqref{ueq}
gives a contradiction. Let $\ep\downarrow0$ and repeat for $v$.
Since $|f_x|\leq K$ on $\{u>0\}$, we have
$0<f_{xx}=(u/g_0(f_x))^{1/\alpha}\leq C$. Consequently
$a=\alpha g_0(f_x)f_{xx}^{\alpha-1}\geq a_*>0$ there.
The corresponding lower bound holds for the reflected pair.
No uniform upper bound for $a$ is required.

For a constant $c>0$ to be fixed, define
\[
 \phi(t,y)=c e^{-(t-t_0)}(e^y-1),\qquad y\geq0 .
\]
Choose $c$ so small that $w>\phi(t_0,u)$ and $w>\phi(t_0,v)$
throughout the open interval at $t_0$. This is possible since
both speeds vanish near the endpoints. Reduce $c$ further so that
\begin{equation}\label{phi}
 C U_0 c e^{U_0}<a_* ,
\end{equation}
with $C$ from Lemma~\ref{lem:algebra} for the common slope bound.

Compare $w$ with both functions simultaneously. If either
inequality first fails to be strict at an interior point, we may
reflect and suppose $w=\phi(t,u)$ there. Such a first contact
is well defined on any compact time interval by considering the
maximum of $\phi(t,\max\{u,v\})/w$, extended by zero at the ends.
At contact $u>0$ and, crucially, $v\leq u$. Apply
Lemma~\ref{lem:algebra} with
$(P,Q)=(f_x,f_{xx})$ and $(Y,Z)=(h_x,h_{xx})$.
If $Z<0$ then $v=-G(Y,Z)$ and the slope bound for $h$ applies.
We obtain
\[
 (\partial_t-a\partial_{xx}-b_0\partial_x)w
 \geq-Cu\,w_x^2 .
\]
At contact $w_x=\phi_y u_x$. By \eqref{ueq},
\begin{align*}
 (\partial_t-a\partial_{xx}-b_0\partial_x)(w-\phi(t,u))
 &\geq-\phi_t+(a\phi_{yy}-Cu\phi_y^2)u_x^2\\
 &=\phi(t,u)+\phi_y(a-Cu\phi_y)u_x^2>0 ,
\end{align*}
where \eqref{phi} was used. This contradicts the sign at a first
zero minimum. Thus $w\geq\phi(t,\max\{u,v\})$ for all $t<T$.
Since $T$ is finite and $e^y-1\geq y$ for $y\geq0$, we obtain
\eqref{wcomp}.
\end{proof}

\begin{remark}\label{rem:affine}
At $\alpha=1/3$ the role of simultaneous comparison can be seen
without Taylor's formula. At an upper contact let $y=h_t$, so
$y\geq-u$. Then
\[
 3u^2(u-y)-(u^3-y^3)=(y-u)^2(y+2u)\geq0.
\]
Here $w_{xx}=u^3-y^3$ and $w_t=u-y$, giving
$w_t\geq w_{xx}/(3u^2)$. A linear function of $u$ multiplied by a
decreasing exponential in time suffices in this case.
\end{remark}

\subsection{Comparison with the diameter and the enclosed area}
At each time choose any diameter of the curve. Write $D_0$ for its
length, $e$ for its direction, $n$ for a unit vector orthogonal to
$e$, and $H$ for the span of the projection of $\Ga_t$ onto $n$.
The choice may depend on $t$. We will never differentiate it.

\begin{lemma}\label{lem:rect}
If negative curvature persists, then as $t\uparrow T$,
\begin{equation}\label{Hcontrol}
 H\to0,\qquad
 M_-:=\norm{\kappa_-}_\infty\leq C H^{1/\alpha},\qquad
 B L\leq M_-L^2=o(H).
\end{equation}
For all sufficiently late times the enclosed domain contains a
rectangle parallel to $e,n$ with side lengths at least $cL,cH$,
respectively. In particular,
\begin{equation}\label{rect}
 cLH\leq A\leq LH,\qquad \rin\geq cH,\qquad H/L\longrightarrow0.
\end{equation}
\end{lemma}
\begin{proof}
By the Hausdorff limit in \cite[Theorem~8.1]{CZ}, $H\to0$.
For a nondegenerate limiting segment this follows by passing to
the limiting diameter endpoints, which must be the ends of the
segment. Choose two fixed nonparallel vertical directions $v_1,v_2$
avoiding $\mathcal V$ and $-\mathcal V$. The bounds of
Proposition~\ref{prop:width} hold for both choices on a common final
interval. In particular both directions are fixed before choosing
a diameter at the time in question. Define
\[
 c_0=\min_{|n|=1}\max_{i=1,2}|v_i\cdot n|>0,
 \qquad C_0=\frac{\max(C_1,C_2)}{c_0},
\]
where $C_i$ is the constant in \eqref{wcomp} for direction $v_i$.
Positivity of $c_0$ follows from nonparallelism and compactness.
Choose $i$ with $|v_i\cdot n|\geq c_0$ at the given time. Every
chord parallel to $v_i$ then has length at most $H/c_0$. At a
point of negative curvature on the upper graph the vertical
speed is $\sqrt{1+f_x^2}\,\kappa_-^\alpha$, and on the lower
graph the magnitude of the outward vertical speed is
$\sqrt{1+h_x^2}\,\kappa_-^\alpha$. All such points are interior
graph points. Applying \eqref{wcomp} yields
\[
 M_-^\alpha\leq C_0 H,\qquad
 \frac{BL}{H}\leq\frac{L^2M_-}{H}
       \leq C_0^{1/\alpha}L(0)^2 H^{(1-\alpha)/\alpha}\to0.
\]
This proves \eqref{Hcontrol} uniformly over the choice of diameter.

Let $K_t$ be the closed convex hull. We claim that
\begin{equation}\label{supporterror}
 (z-X(P))\cdot\nein(P)\geq-BL
       \qquad(P\in\Ga_t,\ z\in K_t).
\end{equation}
By affinity in $z$, it suffices to check the inequality for
$z=X(s)$, parametrising from $P$ by arc length. Use $\te(P)$
and $\nein(P)$ as the coordinate axes. Lift the tangent angle from $\theta(0)=0$ to $\theta(L)=2\pi$.
For $0\leq u\leq v\leq L$,
$\theta(v)-\theta(u)\geq-\int_u^v\kappa_-\dd s\geq-B$.
If $\theta(s)\leq\pi$, this gives $-B\leq\theta(u)\leq\pi+B$
on $[0,s]$, so $\sin\theta(u)\geq-B$. If $\theta(s)>\pi$,
it gives $\pi-B\leq\theta(u)\leq2\pi+B$ on $[s,L]$, so
$\sin\theta(u)\leq B$. In the two cases use, respectively, the
first and second representations in
\[
 (X(s)-X(0))\cdot\nein(0)=\int_0^s\sin\theta(u)\dd u
                    =-\int_s^L\sin\theta(u)\dd u .
\]
This proves \eqref{supporterror}.

If $z\in K_t$ has distance greater than $BL$ from $\partial K_t$,
apply \eqref{supporterror} to $z-\lambda\nein(P)$ with
$BL<\lambda<\dist(z,\partial K_t)$. It follows that
$(z-X(P))\cdot\nein(P)\geq\lambda-BL>0$ for every $P$. Thus
\[
 \partial_s\arg(X-z)
 =\frac{(z-X)\cdot\nein}{|X-z|^2}>0 .
\]
The winding number is positive, so $z$ lies inside $\Ga_t$.

Finally,
\[
 L=-\int_{\Ga_t}(X-X(0))\cdot\kappa\nein\dd s
 \leq D_0(2\pi+2B),\qquad D_0\leq L/2 .
\]
Take coordinates with the diameter from $(0,0)$ to $(D_0,0)$.
After a reflection if necessary, some point $(x_0,h_0)$ satisfies
$h_0\geq H/2$ and $0\leq x_0\leq D_0$ by maximality of the diameter.
The triangle with these three vertices lies in $K_t$. At heights
between zero and $h_0/2$ all horizontal slices contain the interval
$[x_0/2,(x_0+D_0)/2]$. Indeed the slice at height $\lambda h_0$
has endpoints $\lambda x_0$ and $(1-\lambda)D_0+\lambda x_0$
for $0\leq\lambda\leq1/2$.
The concentric half-sized copy of the resulting rectangle has
sides $D_0/4$ and $h_0/4$. Its distance to $\partial K_t$ is
at least $\min(D_0,h_0)/8\geq H/16$. By \eqref{Hcontrol} this
exceeds $BL$ for all late times, so the winding number argument
places the whole smaller rectangle in the original domain.
For $B\leq1$ we have in particular
\[
 A\geq D_0h_0/16\geq\frac{LH}{32(2\pi+2)},\qquad
 \rin\geq H/16 .
\]
The enclosing rectangle has sides $D_0,H$, giving $A\leq LH$.
The last assertion of
\eqref{rect} follows from Proposition~\ref{prop:thin}.
\end{proof}

\section{Strict convexification for all sublinear powers}\label{sec:critical}

Suppose throughout the argument that $\Ga_t$ never becomes strictly
convex. We shall use the consequences of this assumption obtained in
Sections~\ref{sec:diss} and \ref{sec:cap}.

\subsection{The area argument for smaller powers}
For $0<\alpha<1/2$, \eqref{necessary} and \eqref{Hcontrol} give
\begin{equation}\label{remaining}
 T-t\leq C L^b(LM_-^p)^\beta
      = C L^2 M_-^{1-\alpha}
      \leq C L^2 H^{(1-\alpha)/\alpha}.
\end{equation}
Combining \eqref{remaining} with Proposition~\ref{prop:thin} and
\eqref{rect} gives
\[
 cLH\leq A(t)\leq C L^{1-\alpha}(T-t)
          \leq C L^{3-\alpha}H^{(1-\alpha)/\alpha}.
\]
Division by $LH>0$ gives
\begin{equation}\label{smallrange}
 1\leq C L^{2-\alpha}H^{(1-2\alpha)/\alpha}.
\end{equation}
The length stays bounded and $H\to0$. This is impossible whenever
$\alpha<1/2$. In particular, at the affine exponent $\alpha=1/3$
the last power of $H$ is exactly one. No assumption on the
eccentricity or symmetry of the initial curve was used.

\subsection{The turning estimate for a degenerating chord}
From now on assume $1/2\leq\alpha<1$. Let $g\in C^2[0,1]$ be
concave, symmetric about $1/2$, linear with $g(x)=x$ near zero
and strictly increasing on $(0,1/2)$. Put
\[
 I_\alpha=\int_0^\pi(\sin\theta)^{\alpha/p}\dd\theta .
\]
We first prove an estimate in which only the shorter arc appears.

\begin{lemma}\label{lem:cap}
Let $t_j\uparrow T$. Assume that at time $t_j$ a pair $P_j,Q_j$
realises
\[
 r_j=\min_{P\ne Q}\frac{d}{Lg(\ell/L)}\longrightarrow0,
 \qquad x_j=\ell_j/L_j\longrightarrow x_*\in(0,1/2].
\]
Let $\calS_j$ be a shorter arc, oriented from $P_j$ to $Q_j$
counterclockwise. Then
\begin{equation}\label{cap}
 \liminf_{j\to\infty}d_j^\alpha
       \int_{\calS_j}|\kappa|^p\dd s\geq I_\alpha^p .
\end{equation}
\end{lemma}
\begin{proof}
All lengths in the proof are in the original scale. Suppress $j$,
write $\omega=(Q-P)/d$ for the unit chord direction, identifying
points with their positions, and put $\lambda=rg'(x)\geq0$.
By \eqref{firstvar}, $\te_P\cdot\omega=\te_Q\cdot\omega=\lambda$.
Here $\lambda=O(r)$ and $rL=O(d)$ since $g(x_*)>0$.
For all large $j$ the two tangents are distinct. Otherwise the
signed turns on the two arcs would be multiples of $2\pi$, each
at least $-B$, summing to $2\pi$. One would be zero and the
absolute turn there at most $2B=o(1)$. Its chord would have length
at least $(1-o(1))$ times its arc length, contrary to $d=o(L)$
and the fact that both arc lengths are at least $cL$ for some
fixed $c>0$.

\step{Controlling the span in the chord direction}
The two tangents are reflections in the line of the chord.
Their angular separation is $\pi-2\arcsin\lambda$. Since both
arcs have signed turn at least $-B$ and their turns add to $2\pi$,
each has signed turn $\pi+O(r)$. On either arc lift the angle
$\theta$ relative to its initial tangent. The negative variation
bound gives $-B\leq\theta\leq\pi+O(r)+B$. Hence the negative part
of $\sin\theta$ is bounded by $C(r+B)$. As the initial tangent
has projection $\lambda$ onto $\omega$, we have
\[
 \te\cdot\omega=\lambda\cos\theta\ \pm\
                 \sqrt{1-\lambda^2}\sin\theta .
\]
On each arc, either $(\te\cdot\omega)_+$ or
$(\te\cdot\omega)_-$ is bounded by $C(r+B)$, while the signed
integral of $\te\cdot\omega$ is $d$ or $-d$. It follows that the span $W_\omega$ of the
curve in the direction $\omega$ satisfies
\[
 W_\omega\leq \int_{\Ga_t}|\te\cdot\omega|\dd s
       \leq 2d+C(r+B)L\leq C(d+BL).
\]
For the diameter direction $e$ of Lemma~\ref{lem:rect},
$D_0|e\cdot\omega|\leq W_\omega$. Choose the sign of $n\perp e$
with $n\cdot\omega\geq0$. Then
$|n-\omega|\leq\sqrt2|e\cdot\omega|$ and
$H\leq W_\omega+D_0|n-\omega|\leq(1+\sqrt2)W_\omega$.
Since $BL=o(H)$ by \eqref{Hcontrol}, absorption gives
\begin{equation}\label{absorb}
 H\leq C d,\qquad BL=o(d).
\end{equation}

\step{Recovering the constant}
By \eqref{supporterror} and \eqref{absorb},
$\omega\cdot\nein_P\geq-BL/d$, where $BL/d\to0$. The only possibilities are
$\pm\sqrt{1-\lambda^2}$, so the sign is positive. Put
$\epsilon_j=\arcsin\lambda$. On the short arc the angle measured
from $\te_P$ ends at $\pi-2\epsilon_j$, since the final tangent is
the reflection and the signed turn tends to $\pi$. Thus
\[
 \te\cdot\omega=\sin(\theta+\epsilon_j),\qquad
 -B\leq\theta\leq\pi-2\epsilon_j+B .
\]
The negative part of this projection is at most $B$, giving
\[
 \int_{\calS_j}|\te\cdot\omega|\dd s
  \leq d+2BL=(1+o(1))d .
\]
By the chain rule for a primitive of $|\sin\theta|^{\alpha/p}$
and then H\"older's inequality,
\begin{align*}
 \int_{\epsilon_j}^{\pi-\epsilon_j}(\sin\theta)^{\alpha/p}\dd\theta
 &\leq\int_{\calS_j}|\te\cdot\omega|^{\alpha/p}|\kappa|\dd s\\
 &\leq \left(\int_{\calS_j}|\kappa|^p\dd s\right)^{1/p}
       \left(\int_{\calS_j}|\te\cdot\omega|\dd s\right)^{\alpha/p}.
\end{align*}
Raising to the power $p$ and letting $j\to\infty$ proves \eqref{cap}.
\end{proof}

\subsection{The choice of profile and the endpoint}
Define
\[
 A_g=g+(1-x)g',\qquad C_g=g-xg'.
\]
On $(0,1/2]$ concavity gives $A_g\geq C_g\geq0$ and $A_g>0$.
We choose the profile on the shorter-arc range $0<x\leq1/2$
so that
\begin{equation}\label{g}
 \frac{g(-g'')}{A_g^2}\leq\frac{100}{49},\qquad
 g(x)=x\quad(0\leq x\leq1/200).
\end{equation}
Indeed on $[0,1/2]$ let
\[
 \eta(x)=
 \begin{cases}
 0&0\leq x\leq1/200,\\
 100(x-1/200)&1/200\leq x\leq3/200,\\
 1&3/200\leq x\leq1/2,
 \end{cases}
 \qquad y(x)=1-\frac{100}{49}\int_0^x\eta(z)\dd z .
\]
The integral of $\eta$ on this half interval is $49/100$.
Starting with $g=x$ up to $1/200$, solve
$g'/g=y/[1-(1-x)y]$ on the remaining interval. Its denominator is at least $x$ because $0\leq y\leq1$.
Rearranging gives $g'/A_g=y$, and $A_g'=(1-x)g''$. Therefore
\[
 \left(\frac{g'}{A_g}\right)'
 =\frac{g''(A_g-(1-x)g')}{A_g^2}
 =\frac{gg''}{A_g^2}=-\frac{100}{49}\eta .
\]
At $x=1/200$ the right derivative of $g$ is one and its right
second derivative is zero, matching the linear part. Since $y>0$
before $1/2$ and $y(1/2)=0$, the function is increasing on the
open half interval and extends by reflection to a concave $C^2$
function. The estimate in \eqref{g} is used only on the first half.

\begin{proposition}\label{prop:chordslow}
Under the standing assumption of persistent negative curvature
and $1/2\leq\alpha<1$, the chord ratio $d/\ell$ has a uniform
positive lower bound on a final time interval.
\end{proposition}
\begin{proof}
The function $d/(Lg(\ell/L))$ extends to the diagonal with value
one. Its minimum is continuous and positive on every compact
interval of regular times by embeddedness. If the infimum on a
final interval is zero, choose levels $r_j\downarrow0$ below the
initial minimum of this interval and their first hitting times
$t_j\uparrow T$. At a minimising pair compare with the fixed
function $\psi=r_j Lg(x)$, $x=\ell/L$, keeping $r_j$ constant
when differentiating in time. We have $d_t-\psi_t\leq0$ and
\[
 -\psi_t=r_j(A_g P_s+C_g P_l),\quad
 \psi_{\ell\ell}=r_jg''(x)/L,\qquad
 P_s=\int_{\calS_j}|\kappa|^p\dd s,\quad
 P_l=\int_{\Ga_{t_j}\setminus\calS_j}|\kappa|^p\dd s .
\]
These follow from \eqref{length}. If $x\leq1/200$,
Lemma~\ref{lem:hess} gives $d_t\geq0$, whereas
$-\psi_t=r_jP_s>0$. In fact $P_s=0$ would give a straight chord
and ratio one. Thus after passing to a subsequence
$x_j\to x_*\in[1/200,1/2]$.

At the first contact the time derivative inequality and
\eqref{slowvar} give
\[
 r_j(A_gP_s+C_gP_l)\leq -d_t
 \leq 2^{1+\alpha}\rho^{1-\alpha}
         \left(\frac{r_j(-g''(x_j))}{L_j}\right)^\alpha .
\]
Discard $C_gP_l\geq0$, use $\rho\leq1$, and multiply by
$d_j^\alpha/r_j$ with $d_j=r_jL_jg(x_j)$. This gives
\begin{equation}\label{firstcontact}
 d_j^\alpha A_g(x_j)P_s
 \leq 2^{1+\alpha} r_j^{2\alpha-1}
       \big(g(x_j)(-g''(x_j))\big)^\alpha .
\end{equation}
By Lemma~\ref{lem:cap} the lower limit of the left side is at
least $A_g(x_*) I_\alpha^p>0$. For $\alpha>1/2$ the right side
of \eqref{firstcontact} tends to zero. For $\alpha=1/2$ we have
$p=3/2$, and the factor $r_j^{2\alpha-1}$ equals one. Passing to
the limit gives
\[
 A_g(x_*) I_{1/2}^{3/2}
   \leq 2^{3/2}\big(g(x_*)(-g''(x_*))\big)^{1/2}.
\]
Since $A_g(x_*)>0$, squaring and using \eqref{g} implies
\[
 I_{1/2}^3\leq 8\frac{g(x_*)(-g''(x_*))}{A_g(x_*)^2}
                   \leq\frac{800}{49}.
\]
To prove the reverse strict inequality, put
$a=2^{-1/3}>79/100$ and $b=(\sqrt3/2)^{1/3}>95/100$.
Use $\sin\theta\geq3\theta/\pi$ on $[0,\pi/6]$ and integrate the
chords of the concave function $(\sin\theta)^{1/3}$ over
$[\pi/6,\pi/3]$ and $[\pi/3,\pi/2]$. The three contributions give
\[
 \tfrac12 I_{1/2}\geq
 \frac{\pi a}{8}+\frac{\pi(a+b)}{12}+\frac{\pi(b+1)}{12}.
\]
Since $\pi>157/50$, it follows without numerical quadrature that
\[
 I_{1/2}\geq\frac{\pi}{3}\left(\frac54 a+b+\frac12\right)
 >\frac{157}{150}\,\frac{39}{16}>\frac{51}{20},
 \qquad
 \left(\frac{51}{20}\right)^3-\frac{800}{49}
     =\frac{99899}{392000}>0 .
\]
This contradiction provides a positive lower bound for
$d/(Lg(\ell/L))$. Since $g(x)/x$ is bounded away from zero on
$(0,1/2]$, the proposition follows.
\end{proof}

By Lemma~\ref{lem:in} the proposition gives $\rin\geq cL$,
contrary to \eqref{necessary}. Together with \eqref{smallrange}
this proves strict convexification for every $0<\alpha<1$.
In particular neither rotational symmetry nor two reflection
symmetries are needed.

\section{An explicit upper bound for the convexification time}\label{sec:criteria}

We now prove Theorem~\ref{thm:criteria}. The estimate below uses only
the initial curvature oscillation. Its proof uses neither a chord
bound nor an a priori lower bound for the inradius.

\begin{proof}[Proof of Theorem~\ref{thm:criteria}]
Normalise the length to one by setting
\[
 x=s/L,\qquad k=L\kappa,\qquad m=2\pi,\qquad
 \sigma(t)=\int_0^t L(u)^{-p}\dd u .
\]
In this section integrals without limits are on $\R/\mathbb Z$.
Set
\[
\begin{gathered}
 \mu=\int k^2\dd x,\qquad
 \oscE=\mu-m^2=\int(k-m)^2\dd x,\\
 U=\sgn(k)|k|^{p/2},\qquad
 Y=\int|U_x|^2\dd x,\qquad M=\norm{k}_\infty .
\end{gathered}
\]

\step{An energy inequality}
Differentiating $L\int_{\Ga_t}\kappa^2\dd s$ with
\eqref{length} and \eqref{evol} gives
\begin{equation}\label{oscenergy}
 \frac{\mathrm d\oscE}{\mathrm d\sigma}
 \leq-\frac{8\alpha}{p^2}Y+\int(k^2-\mu)|k|^p\dd x .
\end{equation}
Indeed, for the smooth approximation the derivative with respect
to $t$ is
\begin{align*}
 -2L\int_{\Ga_t}\left|\partial_s
       \int_0^\kappa\sqrt{F_\delta'(y)}\dd y\right|^2\dd s
 +L\int_{\Ga_t}\kappa^3 F_\delta(\kappa)\dd s
 -\left(\int_{\Ga_t}\kappa F_\delta(\kappa)\dd s\right)
   \left(\int_{\Ga_t}\kappa^2\dd s\right).
\end{align*}
The inner primitive converges uniformly on bounded intervals to
$(2\sqrt\alpha/p)\sgn(\kappa)|\kappa|^{p/2}$. The limit in the
integrated inequality follows by the same semicontinuity as in
Lemma~\ref{lem:diss}, followed by the change to $x,\sigma$.
For $\alpha\geq1$ use the approximations of Section~\ref{sec:local}
on successive intervals of bounded curvature.
The inequality also holds with initial endpoint zero. One may
start the regularisations with smooth $C^2$ approximations of
$\Ga_0$ and pass first at a fixed positive upper endpoint. The
short-time curvature bound controls the reaction terms down to
zero. In particular $\limsup_{t\downarrow0}\oscE(t)\leq\oscE(0)$.
The reverse lower bound follows from weak lower semicontinuity
of the squared curvature in constant-speed coordinates, using
$C^1$ convergence and bounded curvature. Thus $\oscE$ is
continuous at zero. The convergence of the squared norms and
weak convergence also imply strong $L^2$ convergence of $k$ in
the coordinates $x=s/L$. In particular $B(t)=\int k_-\dd x$ is
continuous at zero, and \eqref{balance} extends to $a=0$ by
taking the limit of the left endpoint after the cutoff limit.

\step{Estimating the reaction term}
The last term in \eqref{oscenergy} equals
\[
 \frac12\iint(k(x)^2-k(y)^2)
              (|k(x)|^p-|k(y)|^p)\dd x\dd y .
\]
The two scalar functions have Lipschitz constants $2M$ and
$pM^{p-1}$ on $[-M,M]$. Since
$\frac12\iint|k(x)-k(y)|^2\dd x\dd y=\oscE$, the expression
is bounded above by $2pM^p\oscE$.

\step{The cost of a curvature zero}
If $k$ has a zero, choose such a point and a point where
$|k|=M$. On each of the two connecting arcs apply the chain rule
to a primitive of $\big||z|^{2/p}-m\big|$ evaluated at $U$.
As $\big||k|-m\big|\leq|k-m|$, this gives
\begin{equation}\label{costzero}
 2\int_0^{M^{p/2}}|z^{2/p}-m|\dd z
 \leq \int |k-m|\,|U_x|\dd x\leq\sqrt{\oscE\,Y}.
\end{equation}
Put $a=p/2$ and $\xi=M/m\geq1$. Direct integration gives
\[
 \frac1{mM^a}\int_0^{M^a}|z^{1/a}-m|\dd z
 =\frac{2\xi^{-a}+a\xi}{1+a}-1
 \geq 2^{1/(1+a)}-1 .
\]
The minimum is attained at $\xi^{1+a}=2$. Thus \eqref{costzero} gives, with
$c_p=2^{2/(p+2)}-1$, the bound
$Y\geq4m^2c_p^2 M^p/\oscE$ whenever a zero exists.
Since \eqref{threshold} gives $H_\alpha=4mc_p\sqrt{\alpha/p^3}$,
it follows that
\begin{equation}\label{oscineq}
 \frac{\mathrm d\oscE}{\mathrm d\sigma}
 \leq-2p\left(\frac{H_\alpha^2}{\oscE}-\oscE\right)M^p .
\end{equation}

\step{Integration on a prescribed interval}
Fix $h<T$ such that there is a curvature zero on every slice of
$[0,h]$. We do not assume that a strictly convex slice occurs
at a later time. On this interval $\oscE>0$, since equality would give
$k\equiv m$. By continuity and
\eqref{oscineq}, the condition $\oscE(0)<H_\alpha$ persists and
$\oscE$ is nonincreasing there. To see this, first restrict to the
connected interval containing zero where $\oscE<H_\alpha$.
The integrated inequality makes $\oscE$ nonincreasing on it, so
continuity extends the assertion through $h$. The chain rule for
continuous functions of bounded variation and $M\geq m$ now imply
\[
 \frac{\mathrm d}{\mathrm d\sigma}(H_\alpha^2-\oscE^2)
 \geq4p m^p(H_\alpha^2-\oscE^2).
\]
Since the left-hand quantity being differentiated is at most
$H_\alpha^2$, integration yields
\[
 \sigma(t)\leq\frac1{4pm^p}
  \log\frac{H_\alpha^2}{H_\alpha^2-\oscE(0)^2}
 \quad(0\leq t\leq h).
\]
Finally \eqref{radius} gives
$\mathrm d\log L/\mathrm d\sigma\leq-m^p$, so
\[
 t=\int_0^{\sigma(t)} L^p\dd\sigma
 \leq \frac{L(0)^p}{pm^p}
       (1-e^{-pm^p\sigma(t)}).
\]
Taking $t=h$ proves \eqref{tstar}. If a strictly convex slice occurs
and $t_{\rm c}>0$, every $0<h<t_{\rm c}$ satisfies the hypothesis
by continuity and the total turn. Let $h\uparrow t_{\rm c}$.
The case $t_{\rm c}=0$ is immediate.
\end{proof}

Corollary~\ref{cor:dents} below applies this estimate to smooth
nonconvex curves with uniformly bounded initial curvature.

\section{Construction and continuation for powers at least one}\label{sec:local}

We now fix $\alpha\geq1$. The speed is locally Lipschitz, but
its derivative may vanish at zero. We give the estimates needed
to pass from strictly parabolic approximations to the geometric
solution and to control the speed on rescaled time intervals.

\begin{proposition}\label{prop:local}
Given an embedded $C^2$ initial curve, there is a unique local
geometric solution of \eqref{flow}. It admits a purely normal
parametrisation with continuous curvature. If a finite maximal
embedded time $T$ satisfies
\[
 \sup_{0\leq t<T}\norm{\kappa}_\infty<\infty,\qquad
 d\geq c\ell \text{ for all pairs and all } 0\leq t<T
\]
for some $c>0$, then the flow extends past $T$ as an embedded
solution. Moreover, on any interval $[t_1,t_2]$ where
$|\kappa|\leq M$, $L\leq L_*$ and $t_2-t_1\geq\eta>0$, we have
\begin{equation}\label{speedenergy}
 \int_{\Ga_{t_2}}|\partial_s\F(\kappa)|^2\dd s
       \leq C(\alpha,M,L_*,\eta).
\end{equation}
\end{proposition}

\begin{proof}
\step{Uniform existence time for approximants}
Approximate the initial embedding in $C^2$ by smooth embeddings,
parametrised at constant speed, and use \eqref{regspeed} for
$0<\delta\leq1$. The regularised problem is strictly parabolic
on bounded curvature intervals. The local existence, continuation
and embeddedness results in \cite[Propositions~1.2 and~1.5]{CZ}
apply. Write $V=F_\delta(\kappa)$, $a=F_\delta'(\kappa)$,
omitting $\delta$ on the geometric quantities. At a maximum of
$|\kappa|$, \eqref{evol} gives the upper right derivative estimate
\[
 D^+\norm{\kappa}_\infty\leq
 C_\alpha(1+\norm{\kappa}_\infty^{1+\alpha})\norm{\kappa}_\infty .
\]
Here $D^+$ denotes the upper right Dini derivative. If the true
initial curvature is bounded by $M$, the approximants can be
chosen with initial bound $M+1$. ODE comparison yields a time
$s_0=s_0(\alpha,M)>0$ on which all approximants exist and satisfy
$|\kappa|\leq2(M+1)$. In particular $0<a\leq C$, with no need for
a lower bound independent of $\delta$.

\step{Two estimates for the speed}
In the normal gauge $[\partial_t,\partial_s]=\kappa V\partial_s$,
and $V_t=a(V_{ss}+\kappa^2 V)$. Set $Y=\int V_s^2\dd s$.
Using \eqref{evol} and integrating by parts we have
\begin{align}
 \frac{\mathrm d}{\mathrm dt}\int W_\delta(\kappa)\dd s
 &= -Y+\int(\kappa^2V^2-\kappa V W_\delta(\kappa))\dd s
 \leq-Y+C,\label{energy1}\\
 Y'&=-2\int aV_{ss}(V_{ss}+\kappa^2V)\dd s
                  +\int\kappa V V_s^2\dd s \notag\\
 &\leq-\int aV_{ss}^2\dd s+C(1+Y).\label{energy2}
\end{align}
The constants depend only on $\alpha$, the length and curvature
bounds and the length of the time interval. In particular,
$\int_0^{s_0}Y\dd t\leq C$. For $0<\eta<s_0$ choose a time in
$(0,\eta/2)$ with $Y\leq2C/\eta$. Apply Gronwall's inequality to
\eqref{energy2} from this time and integrate again. Since $a^2\leq Ca$,
\begin{equation}\label{interior}
 \sup_{\eta\leq t\leq s_0}Y(t)+
 \int_\eta^{s_0}\!\!\int(aV_{ss}^2+|V_t|^2)\dd s\dd t\leq C_\eta .
\end{equation}

\step{Compactness on positive time intervals}
Write $\xi\in\R/\mathbb Z$ for a material parameter and
$G=|X_\xi|$. Then
\begin{equation}\label{material}
 G_t=-\kappa VG,\qquad \te_\xi=G\kappa\nein,\qquad
 \te_t=V_s\nein,\qquad X_t=V\nein .
\end{equation}
The first equation gives uniform positive upper and lower bounds
for $G$. Thus the $L^2$ norms in $\dd s$ and $\dd\xi$ are equivalent.
Equation \eqref{interior} implies a spatial $1/2$-H\"older bound
for $V$. For a time increment $h>0$ average $V$ on a material
interval of length $\sqrt h$ around the point under consideration.
The difference between each value and its average is bounded by
$C_\eta h^{1/4}$. The difference between averages is bounded by
$h^{1/2}h^{-1/4}\norm{V_t}_{L^2(\dd\xi\dd t)}$, of the same order.
This gives a common time modulus. Furthermore
\[
 |F_\delta(z_1)-F_\delta(z_2)|
 \geq\alpha\left|\int_{z_1}^{z_2}|y|^{\alpha-1}\dd y\right|
 \geq 2^{1-\alpha}|z_1-z_2|^\alpha ,
\]
so the curvatures are equicontinuous away from the initial time.

By \eqref{energy1} and \eqref{material},
$\norm{\te(t)-\te(t')}_{L^2(\dd\xi)}\leq C|t-t'|^{1/2}$,
including $t'=0$. The spatial Lipschitz bound on $\te$ promotes
this to a uniform time modulus by averaging over short intervals.
Positions are equicontinuous by \eqref{material}. We can therefore
extract subsequences converging uniformly in $X,\te$ up to time
zero and in $\kappa,V$ on every positive compact time interval.
The identity
\[
 G(\xi,t)=G(\xi,0)
       \exp\left(-\int_0^t\kappa(\xi,u)V(\xi,u)\dd u\right)
\]
passes uniformly to the limit by cutting off a short initial
interval and using boundedness there. It follows that $X_\xi=G\te$
and $\te_\xi=G\kappa\nein$ in the limit, and that the convergence
in arc length coordinates is spatially $C^2$ at positive times.
In particular the limit is an immersion on $[0,s_0]$ and is
embedded at least for a short time by $C^1$ convergence to the
initial embedding.

\step{The initial curvature trace}
Choose any material point as the origin of signed arc length $s$
on a small arc. At fixed $s$ the speed of the approximant solves
\[
 V_t\big|_s=a V_{ss}+B_0 V_s+a\kappa^2 V,\qquad
 B_0(s,t)=\int_0^s\kappa V\dd s' .
\]
Indeed the arc length of a fixed material point changes at rate
$-B_0$. All coefficients and the source term are uniformly bounded
on a common small cylinder. The initial speeds are equicontinuous
in arc length by $C^2$ approximation and the uniform Lipschitz
bound for $F_\delta$ on the curvature range. For any $\ep>0$ use
the two functions
\[
 V(0,0)\ \pm\ (\ep+C_\ep s^2+D_\ep t)
\]
on a cylinder $|s|\leq r$. First take $C_\ep$ to dominate the
oscillation on the initial and lateral boundaries. Then choose
$D_\ep>2C_\ep(\sup a+r\sup|B_0|)+\sup|a\kappa^2V|$.
The maximum principle bounds $|V(0,t)-V(0,0)|$ by
$\ep+D_\ep t$ uniformly in the chosen point and $\delta$.
The inverse modulus just proved gives the trace for $\kappa$.
The limit thus satisfies the position and metric equations in
\eqref{material} with $V=\F(\kappa)$ up to time zero.

\step{Geometric uniqueness}
Represent two solutions with common initial curve as normal graphs
over the same smooth reference embedding $Y(x)$, parametrised by arc
length, with tangent $T_0$, normal $N_0$ and curvature $k_0$.
One may use a sufficiently close smooth approximation of the initial
embedding. For $X=Y+zN_0$ put $A_0=1-k_0z>0$ and
$B_1=(A_0^2+z_x^2)^{1/2}$. Differentiating
$X_x=A_0T_0+z_xN_0$ yields
\[
 z_t=\frac{B_1}{A_0}\F\left(
 \frac{A_0z_{xx}+k_0 A_0^2+k_0'zz_x+2k_0z_x^2}{B_1^3}\right).
\]
The right side is nondecreasing in $z_{xx}$ and locally Lipschitz
in $z,z_x$ on bounded sets with $A_0$ separated from zero.
At a positive spatial maximum of the difference of the two graph
functions, their first derivatives agree and their second
derivatives are ordered. Hence the upper right derivative of the
maximum of the positive part is bounded by a constant times this
maximum. Gronwall's inequality and interchange of the solutions
prove equality. Repeating on overlapping intervals proves uniqueness
as long as both flows are embedded.

\step{Transfer of estimates and continuation}
Restart the construction at $t_2-h$ with
$h=\min\{\eta/2,s_0(\alpha,M)/2\}$. The limit immersion constructed
on this interval agrees with the given embedded solution by
uniqueness. It cannot lose embeddedness earlier, since at a putative
first loss its image would still agree with the embedded solution
and the parametrisation has positive metric factor and degree one.
The estimates \eqref{energy1}--\eqref{interior} apply with the
restarted time. At the final slice the speeds converge uniformly
and their derivatives in $\xi$ converge weakly in $L^2$ along a
subsequence. As $G_\delta$ converges uniformly to $G>0$, we get
\[
 \int \frac{|V_\xi|^2}{G}\dd\xi
 \leq\liminf_{\delta\downarrow0}
       \int\frac{|(V_\delta)_\xi|^2}{G_\delta}\dd\xi,\qquad
 V_\delta=F_\delta(\kappa_\delta),\quad V=\F(\kappa).
\]
This proves \eqref{speedenergy}. The estimate controls the spatial
derivative of the speed. Dividing by $\F'(\kappa)$ to estimate
$\kappa_s$ at a zero is unavailable when $\alpha>1$.

For continuation, restart at a time less than $s_0/2$ before $T$.
The resulting immersion is defined beyond $T$ and agrees with the
flow up to $T$. The uniform bound $d\geq c\ell$ passes to its
time-$T$ slice. Since $G$ has a positive lower bound for the
restarted parametrisation, distinct points have positive intrinsic
distance there. Thus the slice is embedded, and openness of
embeddedness in $C^1$ gives an extension.
\end{proof}

\subsection{Loss of negative curvature on a common local time interval}

\begin{corollary}\label{cor:dents}
For every fixed $\alpha>1$ there exist $h_*>0$ and smooth
embedded closed nonconvex initial curves $\Ga_0^\ep$ of length
$2\pi$, with uniformly bounded initial curvature, such that their
solutions are embedded on $[0,h_*]$ and
\[
 B_\ep(0)>0,\qquad B_\ep(h_*)=0,\qquad
 \min_{\Ga^\ep_{h_*}}\kappa>0 .
\]
Their strict convexification times tend to zero. These assertions
use only Proposition~\ref{prop:local} and the interval estimate of
Theorem~\ref{thm:criteria}.
\end{corollary}
\begin{proof}
Choose $0<\ep<\pi/4$ and a nonnegative smooth $\pi$-periodic
function $\chi_\ep$ of maximum one supported in an interval of
length $\ep$ in each period. Prescribe unit-speed curvature on
$\R/(2\pi\mathbb Z)$ by
\begin{equation}\label{dent}
 \kappa_\ep(s)=1+2\bar\chi_\ep-2\chi_\ep(s),\qquad
 \bar\chi_\ep=\frac1\pi\int_0^\pi\chi_\ep(s)\dd s .
\end{equation}
The tangent with angle $\theta_\ep(s)=\int_0^s\kappa_\ep(u)\dd u$
satisfies $\te_\ep(s+\pi)=-\te_\ep(s)$. Its integral therefore
defines a closed curve. We have $\norm{\kappa_\ep}_\infty\leq2$,
$\min\kappa_\ep=-1+2\bar\chi_\ep<0$ and
$\norm{\te_\ep-\te_\circ}_\infty\leq C\ep$, where
$\te_\circ(s)=(\cos s,\sin s)$. Also
\[
 \oscE_\ep(0)=2\pi\int_0^{2\pi}(\kappa_\ep-1)^2\dd s
             =8\pi\int_0^{2\pi}(\chi_\ep-\bar\chi_\ep)^2\dd s
             \leq16\pi\ep.
\]
In particular these curves are $C^1$ close to a circle and are
embedded for small $\ep$.

We justify a common embedded lifespan without using a global
distance estimate. The construction in Proposition~\ref{prop:local}
gives immersions for a common time $s_0=s_0(\alpha,2)>0$, with
uniform curvature bound. Use the initial arc length as material
label $\xi$. On this interval, \eqref{material} and \eqref{energy1}
give, first for the smooth approximations and then in the limit,
\[
 |G-1|\leq Ct,\qquad \norm{\te_\xi}_\infty\leq C,\qquad
 \norm{\te(\cdot,t)-\te(\cdot,0)}_{L^2(\dd\xi)}\leq C\sqrt t .
\]
The constants are independent of derivatives of the initial
curvatures. Averaging the tangent difference on an interval of
length $t^{1/3}$ bounds its supremum by
$C(t^{1/3}+t^{-1/6}\sqrt t)\leq C' t^{1/3}$. Thus
$\norm{X_\xi(\cdot,t)-\te_\circ}_\infty\leq C(\ep+t^{1/3})$.
For two labels at shorter parameter distance $\Delta\leq\pi$,
integration along that parameter interval gives
\[
 |X(\xi,t)-X(\xi',t)|
 \geq 2\sin(\Delta/2)-C(\ep+t^{1/3})\Delta
 \geq\big(2/\pi-C(\ep+t^{1/3})\big)\Delta .
\]
Take a fixed $h_*\in(0,\min\{1,s_0\})$ and then $\ep$ sufficiently
small so that the last coefficient is positive on $[0,h_*]$.

For this fixed $\alpha$, the bound $t_{\rm b}$ in \eqref{tstar}
is $O_\alpha(\ep^2)$, since $R(0)=1$ and $\oscE_\ep(0)=O(\ep)$.
If a zero were present on every slice through $h_*$, then
$h_*\leq t_{\rm b}$, a contradiction for small $\ep$. At a
zero-free time the total turn forces $\kappa>0$. Once the minimum
is positive it cannot decrease, by the minimum principle applied
in the region of positive curvature. This proves the claim and the
time estimate. The example contradicts a universal conservation
law for $B$ on embedded solutions, independently of
Theorem~\ref{thm:fast} or Theorem~\ref{thm:super}.
\end{proof}

\section{Distance comparison for powers at least one}\label{sec:fast}

Here $\alpha\geq1$, $p=1+\alpha$, and $\tau,R$ are as in
\eqref{time}. We first isolate the algebra needed at a contact pair.
A bound for $b_1+b_2$ alone cannot control $\F(b_1)+\F(b_2)$
when $\alpha>1$ and the two arguments have different signs.

\subsection{The determinant estimate}

\begin{lemma}\label{lem:fastcontact}
In the setting of Lemma~\ref{lem:hess}, if $\psi_{\ell\ell}<0$
and $\alpha\geq1$, then
\begin{equation}\label{fastcontact}
 d_t\geq-K^p d,\qquad K=2\sqrt{-\psi_{\ell\ell}/d}.
\end{equation}
\end{lemma}
\begin{proof}
It suffices to consider the reflected tangents in \eqref{hess}.
Put
\[
 \lambda=\frac{Kd}{2\rho},\qquad u_i=b_i/K,\qquad
 h=\frac{u_1+u_2}{2},\quad z=\frac{u_1-u_2}{2}.
\]
If $h\leq0$, then $d_t\geq0$. Suppose $h>0$. In the orthonormal
basis $(1,1)/\sqrt2,(1,-1)/\sqrt2$, divide \eqref{hess} by
$\rho K$ to obtain
\[
 \begin{pmatrix}\lambda^{-1}-h&-z\\-z&\lambda-h\end{pmatrix}
 \succeq0.
\]
The diagonal and determinant inequalities imply
\begin{equation}\label{det}
 h\leq\min\{\lambda,\lambda^{-1}\}\leq1,\qquad
 z^2\leq1-(\lambda+\lambda^{-1})h+h^2\leq(1-h)^2.
\end{equation}
In particular both $u_i$ are at most one. If both are nonnegative,
$\F(u_1)+\F(u_2)\leq2h\leq2\lambda$.

In the remaining case write the arguments as $u,-v$ with
$0\leq v<u\leq1$. Then $h=(u-v)/2$ and $z^2=(u+v)^2/4$.
By \eqref{det},
\[
 1-uv=1+h^2-z^2\geq(\lambda+\lambda^{-1})h,\qquad
 \frac{u-v}{1-uv}\leq\frac{2\lambda}{1+\lambda^2}.
\]
For $0<x<1$ put $s=-\log x$. Convexity of the hyperbolic sine
on $[0,\infty)$ gives
\[
 \frac{\alpha x^{\alpha-1}(1-x^2)}{1-x^{2\alpha}}
 =\frac{\alpha\sinh s}{\sinh(\alpha s)}\leq1 .
\]
Thus $(\arctanh(x^\alpha))'\leq(\arctanh x)'$. Integrate from
$v$ to $u$, apply the increasing hyperbolic tangent, and use its
subtraction formula. We find
\[
 u^\alpha-v^\alpha\leq\frac{u^\alpha-v^\alpha}{1-u^\alpha v^\alpha}
 \leq\frac{u-v}{1-uv}\leq\frac{2\lambda}{1+\lambda^2}\leq2\lambda .
\]
The case $u=1$ follows by a limit. Now \eqref{velocity} gives
$d_t\geq-2\rho K^\alpha\lambda=-K^p d$.
\end{proof}

\subsection{Evolution of the chord profile}

\begin{proof}[Proof of Theorem~\ref{thm:fast}]
\step{The two-point estimate}
Use the profile in \cite[Theorem~1]{AB}, written in the original
length scale as
\[
 q=\ell/(2R),\qquad f(q,a)=a^{-1}\arctan(a\sin q),\qquad
 0\leq q\leq\pi/2 .
\]
It is symmetric under $q\mapsto\pi-q$ and strictly concave on
$(0,\pi)$. We first choose $a_0>0$ large enough for the strict
initial inequality $d>2R f(q,a_0)$ at every distinct pair.
Near the diagonal $d/(2R)\geq q-Cq^3$ uniformly by bounded
curvature. Moreover
\[
 q-f(q,a)\geq q-a^{-1}\arctan(aq)
 =\int_0^q\frac{a^2s^2}{1+a^2s^2}\dd s
 \geq\frac{a^2q^3}{3(1+a^2q^2)} .
\]
Choose $q_0>0$ small enough that $1/(3q_0^2)>C$, and then take
$a_0$ large for $0<q\leq q_0$. On the remaining compact set the
initial chord is bounded below and $f\leq\pi/(2a)$, so enlarging
$a_0$ suffices.

Fix $0<\ep<1$ and compare with
\begin{equation}\label{pert}
 \psi=(1-\ep)2R f(q,a),\qquad a=a_0 e^{-(1-\ep)\tau}.
\end{equation}
The diagonal limit of $\psi/\ell$ is $1-\ep$. On every compact
time interval of existence the limit of $d/\ell$ at the diagonal
is one uniformly. Thus any first contact away from the initial
time occurs at distinct points. At such a contact define
\[
 \theta=\arccos f_q,\qquad D=-f_{qq}/f,\qquad
 H_f=-af_a/f,\qquad w=qf_q/f .
\]
Since $f_q=\cos q/(1+a^2\sin^2q)$, we have
$q\leq\theta\leq\pi/2$. Also $D>0$, $0\leq w\leq1$ by concavity,
and $H_f>0$ because $\arctan x>x/(1+x^2)$ for $x>0$.
Substituting $d=\psi$ into \eqref{fastcontact} gives
\begin{equation}\label{dcontact}
 K^2=D/R^2,\qquad d_t\geq-R^{-p}D^{p/2}d .
\end{equation}

The absolute turn on the shorter arc is at least $2\theta$.
In the reflected case its endpoint tangents have angular distance
$2\arccos((1-\ep)f_q)\geq2\theta$. In the equal-tangent case the
component perpendicular to $\omega$ has integral zero on the arc
and is nonzero at the endpoints. The tangent must pass through a
direction parallel or antiparallel to the chord and return to its
initial direction. The distance to either such direction is at
least $\theta$. This proves the assertion in both cases.
H\"older's inequality and \eqref{length} now imply
\[
 -\frac{\ell_t}{\ell}\geq\left(\frac{2\theta}{\ell}\right)^p
 =R^{-p}(\theta/q)^p,\qquad -\frac{L_t}{L}\geq R^{-p}.
\]
Logarithmic differentiation of \eqref{pert} gives
\begin{align}
 -\frac{\psi_t}{R^{-p}\psi}
 &=R^p\left((1-w)\frac{-L_t}{L}
      +w\frac{-\ell_t}{\ell}\right)-(1-\ep)H_f \notag\\
 &\geq 1-w+w(\theta/q)^p-(1-\ep)H_f .\label{psit}
\end{align}

Put $A_2=1-w+w(\theta/q)^2\geq1$. Direct differentiation gives
\[
 f+af_a=\frac{\sin q}{1+a^2\sin^2 q},\qquad
 f_{qq}=-\frac{\sin q}{1+a^2\sin^2q}
        -\frac{2a^2\sin q\cos^2 q}{(1+a^2\sin^2q)^2}.
\]
Using $\cos\theta=f_q$ we obtain
\begin{equation}\label{profileid}
 f(A_2-D-H_f)= f_q\left[
 \frac{\theta^2-q^2}{q}
 -\frac{2(\cos q-\cos\theta)}{\sin q}\right]\geq0 .
\end{equation}
Indeed $\sin u/u$ decreases on $[q,\theta]$ and integration
gives $\cos q-\cos\theta\leq(\theta^2-q^2)\sin q/(2q)$.
To pass from the quadratic estimate to power $p$, convexity of
$x^{p/2}$ on $[0,\infty)$ gives
\[
 1-w+w(\theta/q)^p\geq A_2^{p/2}.
\]
By \eqref{profileid}, $0<D\leq A_2-H_f$. Since $A_2\geq1$,
\[
 A_2^{p/2}-D^{p/2}
 \geq A_2^{p/2-1}(A_2-D)\geq H_f .
\]
Combining \eqref{dcontact} and \eqref{psit} we conclude
$d_t-\psi_t\geq\ep H_f R^{-p}d>0$, contradicting first contact.
Letting $\ep\downarrow0$ proves the chord inequality.
Concavity in $q$ gives $f(q,a)/q\geq2\arctan(a)/(\pi a)$, and
the right side decreases in $a$. This proves the stated linear
lower bound.

\step{The absolute curvature bound}
Fix $t<T$ and $P\in\Ga_t$. Let the other endpoint approach $P$
from one side. By Lemma~\ref{lem:cubic} and the Taylor expansion of
the explicit comparison function at $q=0$,
\[
 \begin{aligned}
 d&=\ell-\frac{\kappa(P,t)^2}{24}\ell^3+o_{P,t}(\ell^3),\\
 2R f(q,a)&=\ell-\frac{1+2a^2}{24R^2}\ell^3+O_t(\ell^5).
 \end{aligned}
\]
Subtract the second line from the first, divide by $\ell^3$,
and use \eqref{chordfast}. Letting $\ell\downarrow0$ yields
$\kappa(P,t)^2\leq(1+2a^2)/R^2$. Only now do we take the supremum
over $P$ to obtain \eqref{curvfast}. The remainder in \eqref{cubic}
is needed at a fixed point and a fixed regular time. No control
of its modulus as $t\uparrow T$, or of $\kappa_s$ at any point,
is required.
\end{proof}

\subsection{From an absolute curvature bound to positive curvature}

\begin{proposition}\label{prop:fastend}
For $\alpha\geq1$ the maximal solution satisfies $R(t)\downarrow0$,
$\tau(t)\uparrow\infty$ and
\[
 \norm{R\kappa-1}_{L^\infty(\Ga_t)}\leq C e^{-2\tau/3}
 \quad\text{for all sufficiently late times}.
\]
In particular the curve becomes strictly convex.
\end{proposition}
\begin{proof}
The maximal time is finite by \eqref{radius}. If $R$ had a
positive limit, Theorem~\ref{thm:fast} would bound the curvature
and the chord ratio, contradicting Proposition~\ref{prop:local}.
Write $x=s/R$ and $k=R\kappa$ on the circle of length $2\pi$.
By \eqref{length} and \eqref{curvfast},
\begin{equation}\label{logR}
 1\leq-\frac{\mathrm d\log R}{\mathrm d\tau}
 =-\frac1p\frac{\mathrm d R^p}{\mathrm dt}
 =\frac1{2\pi}\int_0^{2\pi}|k|^p\dd x
 \leq(1+2a_0^2 e^{-2\tau})^{p/2}.
\end{equation}
Thus $\tau\to\infty$ and $R(t)^p$ is comparable with $T-t$.
In the normal gauge the speed is bounded by
$C(T-t)^{-\alpha/p}$, an integrable function. As $L\to0$, the
positions converge to a single point.

Since $\int_0^{2\pi}k\dd x=2\pi$ and $k\leq1+a_0^2 e^{-2\tau}$,
\begin{equation}\label{L1}
 \int_0^{2\pi}|k-1|\dd x
 =2\int_0^{2\pi}(k-1)_+\dd x\leq4\pi a_0^2 e^{-2\tau}.
\end{equation}
In fact $\int_0^{2\pi}|k|\dd x=2\pi+2B(t)$, so the absolute
curvature bound \eqref{curvfast} also yields
\begin{equation}\label{Bfast}
 0\leq B(t)\leq\pi\big(\sqrt{1+2a^2}-1\big)
              \leq \pi a_0^2e^{-2\tau}.
\end{equation}
This decay is consistent with Proposition~\ref{prop:balance}.
It does not by itself exclude negative curvature on intervals of
vanishing length. For that purpose we use \eqref{speedenergy}. Fix a late time $t_j$ and scale space by $R_j^{-1}$ and
time by $R_j^{-p}$, where $R_j=R(t_j)$. The interval
$[t_j-R_j^p,t_j]$ becomes $[-1,0]$. Throughout it $R(t)\geq R_j$
and $R(t)^p\leq C R_j^p$ by \eqref{logR}. The scaled lengths and
curvatures are therefore uniformly bounded. Applying
\eqref{speedenergy} at the right endpoint yields
$\int_0^{2\pi}|\partial_x\F(k)|^2\dd x\leq C$, uniformly in $j$.

On the bounded range of $k$, $\F$ is Lipschitz, so
$\norm{\F(k)-1}_1\leq C e^{-2\tau}$ by \eqref{L1}. Averaging
over a subarc of length $h\leq1$ at an arbitrary point, and using
Cauchy--Schwarz for the oscillation, gives
\[
 |\F(k)-1|\leq C(h^{-1}e^{-2\tau}+\sqrt h).
\]
Take $h=e^{-4\tau/3}$. For large $\tau$ the speed lies in
$[1/2,3/2]$, where its inverse is Lipschitz. This proves the claim.
\end{proof}

\section{The limiting shape and the second Fourier mode}\label{sec:asym}

\begin{proof}[Completion of the proofs of Theorems~\ref{thm:main} and~\ref{thm:super}]
For $0<\alpha<1$, positivity on a final interval was proved in
Section~\ref{sec:critical}. For $\alpha=1$ it follows from
Grayson's theorem \cite{Gr}, or from Proposition~\ref{prop:fastend}.
For $\alpha>1$, Propositions~\ref{prop:local} and~\ref{prop:fastend}
supply the unique embedded solution and positivity on a final
interval. After positivity is attained, the equation
is uniformly parabolic on each regular compact time interval.
Local smoothing and the minimum principle allow us to restart at
a smooth strictly convex slice.

By \cite[Theorem~II1.3]{A98} the convex solution shrinks to a
point $P$ for every $\alpha>0$. At $\alpha=1/3$ the results of
\cite{ST,A96} give smooth convergence to an ellipse after rescaling
about $P$ to fixed area. For $\alpha>1/3$, the isotropic convergence
and classification results in \cite{A98,A03} give the unit circle
after normalisation to length $2\pi$. The change from area to
length normalisation preserves smooth convergence since the
perimeter of the area-normalised curve converges to the perimeter
of its limiting circle.

In particular $R\kappa\to1$ uniformly when $\alpha>1/3$. The
equality in \eqref{logR}, which follows from \eqref{length} for all
positive exponents, gives $(R^p)_t\to-p$. Integration up to $T$
gives $R^p/(p(T-t))\to1$, as asserted. For $\alpha\ge1$ this rate
recovers the blow-up rate established by Huang and Bao \cite{HB},
and the rates for all spatial derivatives of the curvature obtained
by Huang \cite{HR}.
\end{proof}

We next record a refinement in the length normalisation. For
earlier estimates on rates for positive integer powers in a
different normalisation, see Cortissoz, Galindo and Murcia
\cite{CGM}. We use the radius of curvature to remove the constant
and first Fourier modes exactly.

\begin{theorem}\label{thm:mode}
Let $\alpha>1/3$ and suppose that a solution of \eqref{flow}
is smooth and strictly convex on a final interval $(t_0,T)$,
shrinks to a point $P$ and, after centring at $P$ and dividing
by $R$, converges smoothly to the unit circle. Set
$\lambda=3\alpha-1$ and use the outer normal angle $\theta$ in
fixed coordinates on that interval.
There exist real constants $a_2,b_2$ such that, for every integer
$j\geq0$,
\begin{equation}\label{expansion}
 R\kappa(\theta,\tau)
 =1+e^{-\lambda\tau}(a_2\cos2\theta+b_2\sin2\theta)
     +O_{C^j}(e^{-2\lambda\tau}) .
\end{equation}
Here $O_{C^j}$ refers to the norm on the angle circle. The
coefficients may both vanish. Moreover $e^\tau R$ tends to a
finite positive limit.
\end{theorem}
\begin{proof}
For the embedded flows studied here, these hypotheses follow
from Theorem~\ref{thm:main} if $1/3<\alpha\leq1$ and from
Theorem~\ref{thm:super} if $\alpha>1$. The argument uses only
the final interval. By \eqref{length} and $R\kappa\to1$,
$(R^p)_t\to-p$. Thus $R^p\sim p(T-t)$ and $\tau\to\infty$. Put
\[
 r=(R\kappa)^{-1},\qquad u=r-1,\qquad
 m(\tau)=\frac1{2\pi}\int_0^{2\pi}r^{-\alpha}\dd\theta .
\]
The arc length measure is $Rr\dd\theta$. Length normalisation and
closure imply
\begin{equation}\label{orth}
 \int_0^{2\pi}u\dd\theta=0,\qquad
 \int_0^{2\pi}u e^{i\theta}\dd\theta=0,\qquad
 \int_0^{2\pi}u_\theta^2\dd\theta\geq4\int_0^{2\pi}u^2\dd\theta .
\end{equation}
Indeed the unit tangent is $(-\sin\theta,\cos\theta)$ and its
integral against arc length is zero. For the support function
$s(\theta,t)$ relative to $P$ we have $s_t=-\kappa^\alpha$ at fixed
angle and $s_{\theta\theta}+s=Rr$. Differentiating the latter,
using $R_t=-R^{-\alpha}m$ and $\dd t/\dd\tau=R^p$, gives
\begin{equation}\label{r-eqn}
 r_\tau=-(r^{-\alpha})_{\theta\theta}-r^{-\alpha}+m r .
\end{equation}

\step{An exact exponential upper bound}
Smooth convergence gives $u\to0$ in every $C^j$ norm. Write
$Y_j=\int|\partial_\theta^j u|^2\dd\theta$. On a final time
interval Taylor's formula and \eqref{orth} give $m=1+O(Y_0)$.
Multiplying \eqref{r-eqn} by $u$ yields
\begin{align*}
 \tfrac12 Y_0'
 &=-\alpha\int r^{-\alpha-1}u_\theta^2\dd\theta
   -\int u(r^{-\alpha}-1)\dd\theta+mY_0\\
 &\leq-(\alpha-C\norm{u}_\infty)Y_1
         +(1+\alpha+C\norm{u}_\infty)Y_0\\
 &\leq-(\lambda-C\norm{u}_\infty)Y_0 .
\end{align*}
First this gives $Y_0=O(e^{-\lambda\tau})$. Interpolation with the
uniform $H^1$ bound gives $\norm{u}_\infty=O(e^{-\lambda\tau/4})$,
which is integrable. A second integration gives
$Y_0=O(e^{-2\lambda\tau})$.

To pass to higher derivatives write
\[
 u_\tau=(a u_\theta)_\theta+b u+(m-1),\quad
 a=\alpha r^{-\alpha-1},\qquad
 b=m-\frac{r^{-\alpha}-1}{r-1},
\]
with the quotient extended continuously at one. Both coefficients
have bounded spatial derivatives of every order and $a\geq c>0$.
For $j\geq1$ differentiate $j$ times, test with
$\partial_\theta^j u$ and integrate the divergence term by parts.
The principal part contributes $-\int a|\partial_\theta^{j+1}u|^2$.
Each remaining term in the differentiated flux contains a derivative
of $a$ and a derivative of $u$ of order at most $j$. Cauchy's
inequality therefore gives
\[
 Y_j'\leq-cY_{j+1}+C_j\sum_{i=0}^jY_i .
\]
For every $\eta>0$, Fourier expansion gives
$\sum_{i=0}^jY_i\leq\eta Y_{j+1}+C_{j,\eta}Y_0$
by separating large and small frequencies. Apply this to the
preceding inequality after adding $(2\lambda+1)Y_j$ to both sides.
Then $Y_j'+(2\lambda+1)Y_j\leq C_jY_0$, proving
$Y_j=O(e^{-2\lambda\tau})$ for every $j$. Sobolev embedding gives
$\norm{u}_{C^j}=O(e^{-\lambda\tau})$.

\step{Separation of the second harmonic}
Equation \eqref{r-eqn} now reads
\[
 u_\tau=\mathcal L u+N,\qquad
 \mathcal L=\alpha\partial_{\theta\theta}+1+\alpha,\qquad
 \norm{N}_{C^j}=O(e^{-2\lambda\tau}).
\]
Indeed, for $Q(u)=(1+u)^{-\alpha}-1+\alpha u=O(u^2)$,
$N=-Q_{\theta\theta}-Q+(m-1)(1+u)$. Let $\Pi_2$ project onto
$\cos2\theta,\sin2\theta$. Since $\mathcal L=-\lambda$ on these
modes, $(e^{\lambda\tau}\Pi_2u)'=e^{\lambda\tau}\Pi_2N$ has an
integrable right-hand side with tail $O(e^{-\lambda\tau})$.
For the projection $\Pi_{\geq3}$ onto $|n|\geq3$, the Fourier
multipliers of $e^{s\mathcal L}$ are bounded by
$e^{-(8\alpha-1)s}$ for $s\geq0$. Starting at a fixed late
$\tau_0$, variation of constants gives, in every $H^j$ norm,
\begin{align*}
 \norm{\Pi_{\geq3}u(\tau)}_{H^j}
 &\leq C_j e^{-(8\alpha-1)(\tau-\tau_0)}
    +C_j\int_{\tau_0}^{\tau}
       e^{-(8\alpha-1)(\tau-v)} e^{-2\lambda v}\dd v\\
 &=O(e^{-2\lambda\tau}),
\end{align*}
since $8\alpha-1>2\lambda$. The missing modes vanish by
\eqref{orth}. Using $R\kappa=(1+u)^{-1}=1-u+O_{C^j}(e^{-2\lambda\tau})$
proves \eqref{expansion}, with the sign absorbed into the two
constants. Finally $(\log R+\tau)'=1-m=O(e^{-2\lambda\tau})$
with prime denoting $\tau$ differentiation. Integration proves the
last assertion.
\end{proof}

\appendix
\section{An alternative argument using the support function}\label{app:support}

We give a second way of excluding persistent negative curvature
only for $1/3<\alpha<1$. This appendix makes no assertion for
$\alpha\geq1$. It uses the estimates through
Lemma~\ref{lem:rect} and avoids the chord estimate of
Section~\ref{sec:critical}. The argument adapts the support
integral for convex contractions in \cite[Theorem~II1.4]{A98}.
Here the support is that of the convex hull, while the area is
the area enclosed by the original curve. We keep track of the
difference by estimating the arcs away from support lines.

Assume persistent negative curvature and set $r=1/\alpha-1\in(0,2)$.
Let $\nu=-\nein$ be the exterior normal, let $K_t$ be the closed
convex hull, and for $z\in\operatorname{int}K_t$ put
\[
 h_z(\theta,t)=\max_{X\in\Ga_t}(X-z)\cdot(\cos\theta,\sin\theta),
 \qquad I_z(t)=\int_0^{2\pi}h_z^{-r}\dd\theta,\qquad
 \mathcal F_z=-\frac1r\log I_z-\frac12\log A .
\]
The contact set $E_t$ consists of those points $X$ on the original
curve where the exterior tangent line supports $K_t$, that is,
$(X-z)\cdot\nu=h_z(\nu,t)$, with the direction identified with
its angle. At such points $\kappa\geq0$, by the second derivative
test for the supporting linear functional. The maximum of this
functional is nonincreasing in time. Indeed every maximiser has
normal velocity component $-\kappa^\alpha\leq0$ in the supporting
direction. The upper right derivative of the maximum is at most the
maximum of these time derivatives, as follows by taking limits of
maximisers at later times. Thus the hulls are nested.

Fix a late time $t_0$ and any $t_1\in(t_0,T)$, and keep
$z\in\operatorname{int} K_{t_1}$ fixed on $[t_0,t_1]$. For each
time the support function is Lipschitz in angle. At a direction
of differentiability there is a unique point of support, because
the support value and its derivative determine the two coordinates
of the point in the normal and tangent directions. The time derivative
at such a direction equals $-\kappa^\alpha$ at that point. On the
compact time interval the support has a positive lower bound
depending on $z,t_1$, and the speeds are bounded. Thus dominated
convergence applies in time difference quotients. The one-dimensional
area formula for the normal map on $E_t$, with Jacobian $\kappa$
and multiplicity one almost everywhere, gives
\[
 \int_{E_t}\kappa\dd s=2\pi,\qquad
 \int_{\Ga_t\setminus E_t}|\kappa|\dd s=2B .
\]
Possible straight contact intervals have zero Jacobian.

On $E_t$ use the measure $\dd\mu=h_z(\nu,t)\dd s$ and the
nonnegative function $Z=\kappa^\alpha/h_z(\nu,t)$. For
$M=\int_{E_t}\dd\mu$ the same change of variables yields
\[
 I_z=\int_{E_t}Z^{1/\alpha}\dd\mu,\quad
 J:=\frac1r I_z'=\int_{E_t} Z^{1+1/\alpha}\dd\mu,\quad
 S:=\int_{E_t}\kappa^\alpha\dd s=\int_{E_t}Z\dd\mu .
\]
In particular $MJ\geq I_z S$ by integrating
$(Z(x)-Z(y))(Z(x)^{1/\alpha}-Z(y)^{1/\alpha})\geq0$ twice.
The divergence theorem and \eqref{supporterror} imply
\[
 M=2A-\int_{\Ga_t\setminus E_t}(X-z)\cdot\nu\dd s
 \leq 2A+BL^2.
\]
On the other hand,
\[
 |A'+S|\leq(2B)^\alpha L^{1-\alpha}
 \leq C LH\leq CA
\]
by \eqref{Hcontrol} and \eqref{rect}. If $\eta=\min\{1,r\}$, then
$\rho_0=BL^2/(2A)\leq C L^2H^r\leq C A^\eta$. It follows that
\begin{align*}
 \mathcal F_z'
  &=-J/I_z-A'/(2A)
   \leq-\frac{S}{2A(1+\rho_0)}-\frac{A'}{2A}\\
  &\leq C+C_1 A^{\eta-1}S
   \leq C_2-C_1 A^{\eta-1} A' .
\end{align*}
All constants are independent of $t_1,z$. Integrating uses only
the primitive $A^\eta/\eta$, with no sign condition on $A'$.
Since $h_z(\cdot,t_0)\leq\diam K_{t_0}$, the initial upper bound
for $\mathcal F_z(t_0)$ is uniform. Consequently
\begin{equation}\label{entlower}
 A(t_1)^{r/2} I_z(t_1)\geq c>0 .
\end{equation}

Now choose $z$ to be the centre of the rectangle of
Lemma~\ref{lem:rect} at $t_1$. Measure $\theta$ from its long
axis. Then $h_z\geq c(L|\cos\theta|+H)$, since $H\leq L$.
Writing $\xi=H/L\to0$, we obtain
\[
 A^{r/2} I_z
 \leq C \xi^{r/2}\int_0^{2\pi}(|\cos\theta|+\xi)^{-r}\dd\theta
 \leq C
 \begin{cases}
 \xi^{r/2} & 0<r<1,\\
 \sqrt{\xi}\log(2/\xi)& r=1,\\
 \xi^{1-r/2}&1<r<2 .
 \end{cases}
\]
The last estimate follows by integration near the two simple
zeros of $\cos\theta$. Each bound tends to zero, contradicting
\eqref{entlower}. This argument overlaps with the area argument
on $1/3<\alpha<1/2$ and in particular gives a second proof at
$\alpha=1/2$.

\section*{Declaration of Generative AI Use}

During the preparation of this manuscript, the authors used AI 
to edit the English prose and improve readability. The authors take full responsibility
for the mathematical results, proofs, and final text of the article.

\end{document}